\documentclass[12pt, a4paper]{amsart}
\usepackage{amsmath}
\usepackage{geometry,amsthm,graphics,tabularx,amssymb,shapepar,eucal}
\usepackage{latexsym,amsfonts,amssymb,amsmath,amsxtra,bbm,color,mathrsfs}
\usepackage{amscd}
\usepackage{mathdots}
\allowdisplaybreaks[4]

\usepackage{hyperref}
\usepackage{pdfsync}
\usepackage[all]{xypic}
\usepackage{verbatim}
\usepackage{braket}

\newcommand{\BC}{{\mathbb {C}}}

\newcommand{\BQ}{{\mathbb {Q}}}
\newcommand{\BR}{{\mathbb {R}}}

\newcommand{\CA}{{\mathcal {A}}}
\newcommand{\CB}{{\mathcal {B}}}
\newcommand{\CC}{{\mathcal {C}}}

\newcommand{\CF}{{\mathcal {F}}}
\newcommand{\CG}{{\mathcal {G}}}
\newcommand{\CH}{{\mathcal {H}}}

\newcommand{\CM}{{\mathcal {M}}}

\newcommand{\CO}{{\mathcal {O}}}

\newcommand{\CS}{{\mathcal {S}}}

\newcommand{\CU}{{\mathcal {U}}}
\newcommand{\CV}{{\mathcal {V}}}
\newcommand{\CW}{{\mathcal {W}}}
\newcommand{\CX}{{\mathcal {X}}}
\newcommand{\CY}{{\mathcal {Y}}}

\newcommand{\RL}{{\mathrm {L}}}

\newcommand{\RO}{{\mathrm {O}}}

\newcommand{\RU}{{\mathrm {U}}}

\newcommand{\RZ}{{\mathrm {Z}}}

\newcommand{\GL}{{\mathrm{GL}}}

\newcommand{\Hom}{{\mathrm{Hom}}}

\renewcommand{\Im}{{\mathrm{Im}}}
\newcommand{\Ind}{{\mathrm{Ind}}}

\renewcommand{\Re}{{\mathrm{Re}}}

\newcommand{\SL}{{\mathrm{SL}}}

\newcommand{\bs}{\backslash}

\newcommand{\temp}{\operatorname{temp}}

\newcommand{\diag}{\operatorname{diag}}

\newcommand{\od}{\operatorname{d}}

\newcommand{\oL}{\operatorname{L}}

\newcommand{\oZ}{\operatorname{Z}}

\newcommand{\n}{\mathfrak n}

\newcommand{\Z}{\mathbb{Z}}
\newcommand{\C}{\mathbb{C}}
\newcommand{\R}{\mathbb R}

\newcommand{\ve}{{\vee}}

\newcommand{\abs}[1]{\lvert#1\rvert}

\newcommand{\la}{\langle}
\newcommand{\ra}{\rangle}

\newcommand{\be}{\begin {equation}}
\newcommand{\ee}{\end {equation}}
\newcommand{\bee}{\begin {equation*}}
\newcommand{\eee}{\end {equation*}}

\newcommand{\cf}{\emph{cf.}~}

\newcommand{\bk}{\mathbbm{k}}

\theoremstyle{Theorem}

\theoremstyle{Theorem}

\theoremstyle{Theorem}
\newtheorem{lem}{Lemma}[section]
\newtheorem{corl}[lem]{Corollary}
\newtheorem{thml}[lem]{Theorem}
\newtheorem{leml}[lem]{Lemma}
\newtheorem{prpl}[lem]{Proposition}
\newtheorem{examplel}[lem]{Example}

\theoremstyle{Theorem}

\theoremstyle{Plain}

\newtheorem{remarkl}[lem]{Remark}

\theoremstyle{Definition}

\numberwithin{equation}{section}

\newcommand{\Irr}{\mathrm{Irr}}
\newcommand{\bsl}{\backslash}

\begin{document}

	\title[Bump-Friedberg integrals]{On local Bump-Friedberg integrals}
	
	\author[Y. Jin]{Yubo Jin}
	\address{Institute for Advanced Study in Mathematics, Zhejiang University\\
		Hangzhou, 310058, China}\email{yubo.jin@zju.edu.cn}

	\author[D. Liu]{Dongwen Liu}
	\address{School of Mathematical Sciences,  Zhejiang University\\
		Hangzhou, 310058, China}\email{maliu@zju.edu.cn}

	\author[B. Sun]{Binyong Sun}
	% MCM, HCMS, HLM, CEMS, UCAS,
	\address{Institute for Advanced Study in Mathematics and  New Cornerstone Science Laboratory, Zhejiang University\\
		Hangzhou, 310058, China}\email{sunbinyong@zju.edu.cn}

	\date{\today}
	\subjclass[2020]{22E50, 43A80}
	\keywords{Bump-Friedberg integral; L-function}
	
	\begin{abstract}
		In this paper we establish the archimedean theory of Bump-Friedberg integrals, which in particular settles \cite[Conjectures 4 and 5]{BF90}. %in this case. 
		Moreover, our treatment of principal series representations is uniform for all local fields of characteristic zero. The resulting modifying factors will be used to study the special values of standard automorphic L-functions in future works. 
		%We prove analytic properties especially the functional equations of local Bump-Friedberg integrals for a large class of representations. This includes all principal series representations over arbitrary local fields and all generic Casselman-Wallach representations over archimedean local fields.
	\end{abstract}

	\maketitle
	\tableofcontents
	
	\section{Introduction and the main results}
	
	In \cite{BF90}, Bump and Friedberg introduced a family of zeta integrals in two variables that represent the product of standard L-functions and exterior square L-functions. The local Bump-Friedberg integrals have been studied in \cite{M15, M17} for non-archimedean local fields and \cite{I18, HJ24, HIM26} for archimedean local fields.
	
	In this paper we will establish the archimedean theory of Bump-Friedberg integrals, %almost completely, 
	and our treatment of principal series representations is uniform for all local fields of characteristic zero. In particular, we will prove the functional equation and obtain the expected Artin local $\varepsilon$-factors, which in general are crucial for arithmetic applications. This settles \cite[Conjectures 4 and 5]{BF90} in the archimedean case.
	
	We introduce several notions and state our main results in subsequent subsections.
	
	\subsection{Representations and local factors}
	Let $\bk$ be an arbitrary local field of characteristic zero, with normalized absolute value $|\cdot|_{\bk}$. For $G:=\mathsf G(\bk)$, where $\mathsf G$ is a connected reductive linear algebraic group  over $\bk$, denote by $\Irr(G)$ the set of isomorphism classes of irreducible admissible smooth representations 
	of $G$, which are assumed to be Casselman-Wallach if $\bk$ is archimedean. 
    Let  $\Pi_{\temp}(G)$ be the subset of  tempered unitarizable classes in $\Irr(G)$. 
    %namely the isomorphism classes in $\Irr(G)$ of unitarizable representations  whose smooth matrix coefficients are all in $L^{2+\epsilon}(G^{\rm der})$ for every $\epsilon>0$ when restricted to the derived subgroup $G^{\rm der}$ of $G$. 
    %Let  $\Pi_2(G)$ be the subset of  square-integrable classes in $\Irr(G)$, namely the isomorphism classes in $\Irr(G)$ of unitarizable representations  whose smooth matrix coefficients are all square integrable when restricted to the derived subgroup of $G$. 

	For a positive  integer $n$, write $G_n:=\GL_n(\bk)$ and let $N_n$ be the  upper triangular maximal unipotent subgroup of $G_n$. By convention $G_0=N_0=\{1\}$. Fix a nontrivial unitary character $\psi:\bk\rightarrow \C^\times$, and define a character 
	\begin{equation}\label{psin}
		\psi_n:  N_n\to \BC^\times,\quad [x_{i,j}]_{1\leq i,j\leq n}\mapsto \psi\left(\sum^{n-1}_{i=1}x_{i,i+1}\right).
	\end{equation}
	Denote by $\widehat{ \bk^\times}$ the set of (continuous) characters of $ \bk^\times$.
	To shorten the notation,  in this paper we write $\chi(g) = \chi(\det g)$ and $|g|_ \bk = |\det g|_ \bk$ for $\chi\in \widehat{\bk^\times}$ and $g\in G_n$. 
	
	Consider a representation of $G_n$ given by the normalized smooth parabolic induction 
	\be \label{nt}
	\pi_\lambda =  \Ind^{G_n}_{\overline P}(\tau_\lambda) = \Ind^{G_n}_{\overline P} ( \tau_1 |\cdot|^{\lambda_1}_ \bk \,\widehat\otimes \, \tau_2|\cdot|_\bk^{\lambda_2}\,\widehat\otimes \cdots \widehat\otimes\, \tau_r|\cdot|^{\lambda_r}_\bk),
	\ee
	where 
	\begin{itemize}
		\item $\overline P$ is the lower triangular parabolic subgroup of $G_n$ with Levi subgroup 
		\[
		M=G_{n_1} \times G_{n_2}\times \cdots\times G_{n_r},\quad (r\geq 1,\ n_1, n_2,\dots, n_r\geq 1,\  n_1+n_2+\cdots+n_r=n);
		\]
		\item
		$\tau = \tau_1\,\widehat \otimes \, \tau_2\, \widehat\otimes \cdots\widehat\otimes \, \tau_r \in \Pi_{\temp}(M)$, where $\tau_i\in\Pi_{\temp}(G_{n_i})$;
		\item $\lambda = (\lambda_1, \lambda_2, \dots, \lambda_r)\in \BC^r$; and
		\item $\tau_{\lambda}=\tau_1 |\cdot|^{\lambda_1}_ \bk \,\widehat\otimes \, \tau_2|\cdot|_\bk^{\lambda_2}\,\widehat\otimes \cdots \widehat\otimes\, \tau_r|\cdot|^{\lambda_r}_\bk\in\mathrm{Irr}(M)$.
		%  \in X^*(M)\otimes \BC\cong \BC^r$, where $X^*(M)$ is the character lattice of $M$.   
	\end{itemize}
	Here ``$\,\widehat\otimes\,$" stands for the completed inductive  tensor product. In the non-archimedean case, the smooth representations are equipped with the finest locally convex topologies and the completed inductive  tensor product agrees with the algebraic tensor product. %Note that if $\bk$ is archimedean, then in \eqref{nt} one has that $n_i=1$ or $2$ ($i=1,2,\dots, r$). 
	
	The following facts are well-known:
	\begin{itemize}
		
		\item  $\dim \Hom_{N_n}(\pi_\lambda, \psi_n)=1$. 
		
		\item For fixed $\tau \in \Pi_{\temp}(M)$, $\pi_\lambda$ is irreducible for $\lambda$ outside a measure zero subset of $\BC^r$.
		
		\item Any $\pi \in \Irr_{\rm gen}(G_n)$,  the subset of generic classes in $\Irr(G_n)$,  is isomorphic to an induced representation  $\pi_\lambda$ of the form \eqref{nt}.
	\end{itemize}
	
	As usual %and henceforth 
	``$\Re$" indicates the real part of a complex number. 	We will also use the following notation: for $\lambda=(\lambda_1,\lambda_2, \dots ,\lambda_r) \in \BC^r$, write
	\be \label{minmax}
	\min\Re(\lambda):=\min_{i=1,2,\dots, r} \Re(\lambda_i),\quad \max\Re(\lambda) :=\max_{i=1,2,\dots, r} \Re(\lambda_i).
	\ee
	Following \cite{BP21}, an admissible smooth representation of $G_n$ is called {\it nearly tempered} if it is isomorphic to some
	$\pi_\lambda$ as in \eqref{nt} with  $|\Re(\lambda_i)|<1/4$ for all $i=1, 2, \ldots, r$.
	It is known that nearly tempered representations are irreducible (see \cite{VS80, Z80}). %Write
	%\begin{equation}\label{lambdaoddeven}
	%	\lambda_{\mathrm{odd}}:=(\lambda_1,\lambda_3,\dots)\in\C^{\lfloor\frac{r+1}{2}\rfloor},\qquad\lambda_{\mathrm{even}}:=(\lambda_2,\lambda_4,\dots)\in\C^{\lfloor\frac{r}{2}\rfloor},
	%\end{equation}
	%and similar notations above apply for $\lambda_{\mathrm{odd}}$, $\lambda_{\mathrm{even}}$ as well.

	For $\pi\in \Irr(G_n)$, denote by $\phi_\pi$ the Langlands parameter of $\pi$ under the local Langlands correspondence, which is an  $n$-dimensional  admissible representation of the 
	Weil-Deligne group $W_\bk'$  of $\bk$.  Then we have the standard local factors $\oL(s, \pi)$, $\varepsilon(s, \pi,\psi)$ and $\gamma(s, \pi, \psi)$ defined in terms of $\phi_\pi$ (see \cite{T79}). 
	
	Fix $\chi\in \widehat{\bk^\times}$.  Define the twisted exterior square local factors 
	\be \label{exL}
	\begin{aligned} & \oL(s, \pi, \wedge^2\otimes \chi):= \oL(s, \wedge^2\phi_\pi\otimes \chi),\\
		& \varepsilon(s, \pi, \wedge^2\otimes\chi, \psi) := \varepsilon(s, \wedge^2\phi_\pi\otimes\chi, \psi),\\
		& \gamma(s, \pi, \wedge^2\otimes \chi,\psi) :=  \varepsilon(s, \pi, \wedge^2\otimes\chi, \psi)  \frac{\oL(1-s, \pi^\vee, \wedge^2\otimes \chi^{-1})}{\oL(s, \pi, \wedge^2\otimes \chi)},
	\end{aligned}
	\ee
	where the right hand sides are as in \cite{T79}. Here and henceforth, a superscript ``$\,^\ve$" indicates the contragredient representation. 
	For the parabolic induction $\pi_\lambda$ in \eqref{nt}, define 
	\be \label{exL2nt}
	\begin{aligned}
		\oL(s, \pi_\lambda, \wedge^2\otimes\chi) : = & \prod^r_{i=1} \oL(s+2\lambda_i, \wedge^2\phi_{\tau_i}\otimes\chi) \cdot \prod_{1\leq j< k \leq r} \oL(s+\lambda_j+\lambda_k, \phi_{\tau_j}\otimes\phi_{\tau_k}\otimes\chi),
	\end{aligned}
	\ee
	and define $\varepsilon(s, \pi_\lambda, \wedge^2\otimes\chi,\psi)$ and $\gamma(s, \pi_\lambda, \wedge^2\otimes \chi,\psi)$ similarly. 
	
	By the compatibility of the local Langlands correspondence with parabolic induction and unramified twists, if $\pi_\lambda^0$ denotes the unique Langlands subquotient of $\pi_\lambda$, then
	\[
	\oL(s, \pi_\lambda,  \wedge^2\otimes \chi) = \oL(s, \pi_\lambda^0,  \wedge^2\otimes \chi),%\quad \varepsilon(s, \pi_\lambda, \wedge^2\otimes\chi,\psi) = 
	%\varepsilon(s, \pi_\lambda^0, \wedge^2\otimes\chi,\psi),
	\] 
	where the right-hand side is given by \eqref{exL}, and similarly for $\varepsilon$- and $\gamma$-factors. In particular, the $\RL$-, $\varepsilon$- and $\gamma$-factors in $\eqref{exL}$ and $\eqref{exL2nt}$ coincide when $\pi_\lambda$ is irreducible. 
	
	A similar discussion applies to the standard local factors $\oL(s, \pi_\lambda)$, $\varepsilon(s, \pi_\lambda, \psi)$ and $\gamma(s, \pi_\lambda, \psi)$, which will be omitted.

	\subsection{Bump-Friedberg integrals} \label{sec1.2.2}
	Fix the self-dual Haar measure on $\bk$ with respect to $\psi$.  For integers $n, n'\geq 0$, denote by $\bk^{n \times n'}$ the space of 
	$n\times  n'$ matrices over $\bk$, equipped with the product measure, and write $\bk^n := \bk^{1\times n}$.  Fix the Haar measure on $G_n$ to be 
	\[
	\od\! g = | g|_\bk^{-n}\cdot \prod_{i, j =1,2,\dots, n} \od\! g_{i,j},\quad g=[g_{i, j}]_{n\times n}\in G_n.
	\]
	For $\phi \in \CS(\bk^n)$, the space of Schwartz functions on  $\bk^n$, define its Fourier transform  with respect to  a nontrivial unitary character $\psi'$ of $\bk$ by
	\[
	\CF_{\psi'}(\phi) (x) = \int_{\bk^n} \phi(y) \psi'(y\, {}^t x)\od\! y, \quad x\in  \bk^n.
	\]
	Here and thereafter, ${}^t(\cdot)$ indicates the transpose of a matrix.  
	
	From now on, set 
	\be \label{mm'}
	m :=\lceil n/2\rceil,\quad m' :=\lfloor n/2\rfloor,
	\ee
	so that $n =m+m'$. 
	Define a subgroup 
	\[
	H_n:= \Set{ \begin{bmatrix} g \\ & g' \end{bmatrix} : g\in G_m,  \ g'\in G_{m'}}=G_m\times G_{m'}\subset G_n.
	\]
	We identify a permutation $\sigma\in \frak{S}_n$ with the permutation matrix in $G_n$ whose $(\sigma(i),i)$-th entry is $1$ for all $i=1,2,\dots,n$. Then $\frak{S}_n$ is identified with a subgroup of $G_n$. We introduce the following element of $\frak{S}_n$,
	\be \label{sigmam}
	\sigma_n := \begin{cases}
		\left(\begin{smallmatrix} 1 & 2 & \cdots  & m & m+1 &  m+2 & \cdots & 2m-1 \\
			1 & 3 & \cdots & 2m-1 & 2 & 4 & \cdots &  2m-2  \end{smallmatrix}\right), & \textrm{if }n=2m-1;\\
		\left(\begin{smallmatrix} 1 & 2 & \cdots & m & m+1 & m+2 & \cdots & 2m  \\
			1 & 3 & \cdots & 2m-1 & 2 & 4 & \cdots & 2m \end{smallmatrix}\right), & \textrm{if }n=2m.
	\end{cases} 
	\ee
	Then $H_n':=\sigma_ nH_n\sigma_n^{-1}$ consists of the elements 
	\be \label{Jmap}
	J(g, g'):= \sigma_n  \begin{bmatrix} g \\ & g' \end{bmatrix} \sigma_n^{-1}, \quad \textrm{where } g\in G_m, \ g'\in G_{m'}.
	\ee

	Following \cite{BF90}, for $W\in\mathrm{Ind}_{N_n}^{G_n}\psi_n$ (smooth induction) %$W \in \CW(\pi_\lambda, \psi_n)$ 
	and  $\phi \in \CS(\bk^m)$, we introduce the (twisted) Bump-Friedberg integral 
	\be \label{BFint}
	\begin{aligned}
		\oZ(s, s', W, \phi, \chi)		:  =  \int_{N_{m'}\bsl G_{m'}}\int_{N_m \bsl G_m} W(J(g,g'))\phi(e_m g_{\circ})  \chi(g')|g|_\bk^{s+\frac{m-m'-1}{2}} |g'|_\bk^{s'-s-\frac{m-m'-1}{2}}\od\! g \od\! g',
	\end{aligned}
	\ee 
	where $s$ and $s'$ are two complex variables, $e_m:=(0,0,\dots, 0, 1)\in  \bk^m$ and 
	\[
	g_{\circ}:=\begin{cases}
		g, & \textrm{if }n=2m-1;\\
		g', & \textrm{if }n=2m.
	\end{cases}
	\]
	%This integral converges absolutely when $\Re(s)$ and $\Re(s')$ are sufficiently large.  
	Here and thereafter, the Haar measure on $N_m$  is the product of the fixed Haar measures on $\bk$, and  $N_m \bsl G_m$ is equipped with the right invariant quotient measure. 
	In general, we take right invariant measures on locally compact topological groups and homogeneous spaces under right actions of such groups (when such measures exist) in this paper. 
	
	Let $\pi_\lambda = \Ind^{G_n}_{\overline P}(\tau_\lambda)$ ($\lambda\in\C^r$) be an induced representation of $G_n$ as in \eqref{nt}. Fix a Whittaker linear functional  
    	\[%\begin{equation}\label{whittaker0}
        0\neq \nu_{\tau,\psi}\in \Hom_{N_n\cap M}(\tau, \psi_n|_{N_n\cap M})
        \] %\end{equation}
        which induces a  Whittaker linear functional 
	\[
	J_{ \lambda}\in \Hom_{N_n}(\pi_\lambda, \psi_n)
	\]
	such that 
	\begin{equation}\label{whittaker1}
	J_{ \lambda}(\varphi)=\int_{(N_n\cap M)\backslash N_n} \la \nu_{\tau,\psi}, \varphi(x)\ra\cdot \overline{\psi_n}(x) \od\! x
	\end{equation}
	for all $\varphi\in \pi_\lambda$ whose support is contained in $\overline PN_n$.
	Denote by 
		\begin{equation}\label{whittaker2}
	\CW(\pi_\lambda,\psi_n):=\set{W_\varphi : \varphi\in \pi_\lambda}
	\subset \Ind_{N_n}^{G_n} \psi_n \qquad(\text{smooth induction})
	\end{equation}
    the  Whittaker model of $\pi_\lambda$ with respect to $(N_n, \psi_n)$, where $W_{\varphi}(g)=\la J_{\lambda}, g.\varphi\ra$ for all $g\in G_n$. We equip $\CW(\pi_{\lambda},\psi_n)$ with the quotient topology of $\pi_{\lambda}$.
	
Let $K_{n}$ denote the standard maximal compact subgroup of $G_{n}$ (see Section \ref{ssec:CC}). Write
\[
  \pi_\tau:=\mathrm{Ind}^{K_n}_{K_n\cap \overline P}(\tau),
\]
which is a smooth representation of $K_n$.  For every $\lambda\in \C^r$, the restriction of functions induces an identification 
\[
  (\pi_\lambda)|_{K_n}=\pi_\tau. 
\]
For each $f\in \pi_\tau$, write $f_\lambda $ for the corresponding element in $\pi_\lambda$.

	Let $w_n$ be the longest element of $\frak{S}_n$, i.e., the $n\times n$ anti-diagonal permutation matrix. For $h\in G_n$, denote by $h^\iota: = {}^th^{-1}$  the transpose inverse of $h$. For $W\in \mathrm{Ind}_{N_n}^{G_n}\psi_n$, define $\widetilde{W}\in\mathrm{Ind}_{N_n}^{G_n}\overline{\psi_n}$ by
	\[
	\widetilde{W}(h) := W(w_n  h^\iota),\quad h\in G_n.
	\]
	Note that if $W\in \CW(\pi_\lambda,\psi_n)$, then $\widetilde W\in \CW(\pi_{\lambda}^\iota,\overline {\psi_n})$, where $\pi_{\lambda}^\iota$ denotes the $\iota$-twist of the representation $\pi_{\lambda}$.
	
	For any $\omega\in \widehat{ \bk^\times}$, denote by $\Re(\omega)$ the real number such that 
	\[
	|\omega(a)| =|a|_\bk^{\Re(\omega)}, \quad a\in  \bk^\times.
	\]
% By a vertical strip, we mean a subset of $\C$ of the form $\set{s\in\C : C\leq \Re(s)\leq D}$ with $C,D\in\R$ and $C<D$.
    
	We state our main result on the local theory of Bump-Friedberg integrals as follows.
	
	\begin{thml}[${\rm FE}_n$] \label{thm:FE_n}
		Let $\chi$ be a character of $\bk^{\times}$. For each $\lambda\in\C^r$, consider the representation $\pi_\lambda = \Ind^{G_n}_{\overline{P}}(\tau_\lambda)$ as in \eqref{nt}. Assume that the cuspidal support of $\tau$ is represented by a character of  $(\bk^\times)^n$ when $\bk$ is non-archimedean. %Then the followings hold.
		%		Assume that $\pi_\lambda = \Ind^{G_n}_{\overline{P}}(\tau_\lambda)$ is an induced representation of $G_n$ as in \eqref{nt}, and that 
		%$P$ is assumed to be a Borel subgroup 
		%      the cuspidal support of $\tau$ consists of characters of $(\bk^\times)^n$ when $\bk$ is non-archimedean. 
		%		Let $W\in \CW(\pi_\lambda, \psi_n)$ and $\phi \in \CS( \bk^m)$. Then the followings hold.
		\begin{enumerate}
			\item Suppose that $(s,s',\lambda)\in \C\times \C\times \C^r$ satisfies the inequalities \begin{equation}\label{ss'}
				\Re(s)>-\min\Re(\lambda),\qquad\Re(s')>-2\min\Re(\lambda)-\Re(\chi).
			\end{equation}
            Then for every $W\in \CW(\pi_\lambda, \psi_n)$ and $\phi \in \CS( \bk^m)$, the integral $\oZ(s, s', W, \phi, \chi)$ converges absolutely.
			
		%	and extends to a meromorphic function on $\BC^2$. 
			
			\item  There exists a (unique) continuous function
            \[
         \oZ^\circ(\,\cdot\, ,\, \cdot\, ,\,\cdot, \,\cdot\, ,\, \cdot\, ,  \chi):   \C\times \C\times \C^r\times \pi_\tau\times  \CS( \bk^m)\rightarrow \C
            \]
            that is holomorphic in the first three variables and linear in the last two variables such that 
            \begin{equation}\label{ss'Z}
				\oZ^\circ(s, s',\lambda, f, \phi, \chi) =  \frac{\oZ(s, s', W_{f_\lambda}, \phi, \chi)}{\oL(s, \pi_\lambda)\oL( s', \pi_\lambda, \wedge^2\otimes\chi)}
			\end{equation}
            for all $f\in \pi_\tau$, $\phi \in \CS( \bk^m)$, and $(s,s',\lambda)\in \C\times \C\times \C^r$ satisfying \eqref{ss'}. 
            
%            , the meromorphic function 
%			\begin{equation}\label{ss'Z}
%				(s, s')\mapsto \oZ^\circ(s, s', W, \phi, \chi): =  \frac{\oZ(s, s', W, \phi, \chi)}{\oL(s, \pi_\lambda)\oL( s', \pi_\lambda, \wedge^2\otimes\chi)}
%			\end{equation}
%			is holomorphic on $\C^2$. 

%\item The function $\RZ^\circ$  is of finite order in vertical strips in the following sense: for every $\mu\in \R^r$, there exist $d,d'\in\R$ such that for every vertical strips $\CV,\CV'\subset\C$ one has that
%\[\left|\RZ^{\circ}(s,s',\lambda, f,\phi,\chi) \right|\leq{e^{|s|^d+|s'|^{d'}}}\cdot p_{\CV,\CV'}(W)\cdot q_{\CV,\CV'}(\phi), \]	for all $(s,s',W,\phi)\in \CV\times \CV'\times\CW(\pi_{\lambda},\psi_n)\times \CS(\bk^m)$, where $p_{\CV,\CV'}$ and $q_{\CV,\CV'}$ are continuous semi-norms on $\CW(\pi_{\lambda},\psi_n)$ and $\CS(\bk^m)$ respectively which depend on $\CV$ and $\CV'$. 

\item Let $(s,s',\lambda)\in \C\times \C\times \C^r$. For every $W\in \CW(\pi_\lambda, \psi_n)$ and $\phi \in \CS( \bk^m)$, the following functional equation holds
            \be \label{eq:FE_n}
			\begin{aligned}
				& \RZ^{\circ}(1-s,1-s',\widetilde{W},\widehat{\phi},\chi^{-1})  \\
				=  \ &\omega_{\pi_{\lambda}}(-1)^{n} \varepsilon(s, \pi_\lambda, \psi)  \varepsilon(s', \pi_\lambda, \wedge^2\otimes \chi, \psi)\cdot \RZ^{\circ}(s,s',W,\phi,\chi),
			\end{aligned}
			\ee
			where 
            \[
            \RZ^{\circ}(s,s',W,\phi,\chi):= \frac{\RZ(s,s',W,\phi,\chi)}{\oL(s, \pi_\lambda)\oL( s', \pi_\lambda, \wedge^2\otimes\chi)}\in\C
            \]
            is well-defined by Part (2), 
            $\omega_{\pi_{\lambda}}$ denotes the central character of $\pi_\lambda$, and 
			\[
			\hat\phi :=\begin{cases} 
				\CF_{\overline\psi}(\phi), & \textrm{if  $n$ is odd},\\
				\CF_\psi(\phi), & \textrm{if $n$ is even.}
			\end{cases}
			\]
            
			\item If $\lambda\in \C^r$ satisfies $\max\Re(\lambda)< \min\Re(\lambda)+1/2$, 
			then for every $(s_0, s_0')\in\BC^2$ there exist $W\in \CW(\pi_\lambda,\psi_n)$ and $\phi\in \CS( \bk^m)$ such that 
			$
			\oZ^\circ(s_0, s_0', W, \phi, \chi) \neq 0.
			$
		\end{enumerate}
	\end{thml}
	
	We remark that the L-factors $\RL(s,\pi_{\lambda})$ and $\RL(s',\pi_{\lambda},\wedge^2\otimes\chi)$ are holomorphic when $(s,s',\lambda)\in\C\times \C\times \C^r$ satisfies  \eqref{ss'}. Therefore the right hand side of \eqref{ss'Z} is well defined. Note that if $\pi_\lambda$ is nearly tempered, then the condition in Theorem \ref{thm:FE_n} (4) clearly holds.

    \begin{remarkl} 
	 Assume that $\bk$ is non-archimedean. The unramified calculation of the Bump-Friedberg integral \eqref{BFint} is given in  \cite{BF90}. When $\chi$ is the trivial character, Matringe proves in \cite{M15, M17} the meromorphic continuation of the Bump-Friedberg integral  and shows that the greatest common divisor of the integrals for a representation $\pi\in \mathrm{Irr}_{\rm gen}(G_n)$ equals the L-function $\oL(s, \pi) \oL(s', \pi, \wedge^2)$. 
    	\end{remarkl} 

  \begin{remarkl} 
  When $\chi$ is the trivial character, the functional equation \eqref{eq:FE_n} is conjectured in \cite[Conjecture 4]{BF90}. When $\bk$ is non-archimedean, Matringe proves the existence of a functional equation with a local epsilon factor \cite[Corollary 3.2]{M17}, without identifying that factor with the displayed product of Artin epsilon factors. 
    	\end{remarkl}

	\begin{remarkl} \label{mainthmremark}
		Assume that $\bk$ is archimedean. %Then we have the following remarks regarding Theorem \ref{thm:FE_n}.
		\begin{itemize}
			\item  Every representation in $\Irr_{\rm gen}(G_n)$ is isomorphic to a representation $\pi_\lambda$ as in \eqref{nt}. Thus Theorem  \ref{thm:FE_n} applies to all representations in $\Irr_{\rm gen}(G_n)$. % Theorem  \ref{thm:FE_n} holds when $\pi_{\lambda}$ is replaced by an arbitrary $\pi \in \Irr_{\rm gen}(G_n)$. 
			%It also holds for $\pi_\lambda =\Ind^{G_n}_{\overline{P}}(\tau_\lambda)$ when $\bk$ is nonarchimedean and the cuspidal support of $\tau_\lambda$ consists of characters of $\bk^\times$.
			\item %Theorem \ref{thm:FE_n} (2) implies the functional equation given by \cite[Conjecture 4]{BF90} with 
            The explicit local $\gamma$-factors as in \eqref{exL} clearly satisfy 
			the multiplicativity given by \cite[Conjecture 5]{BF90}.
			\item The earlier works \cite{I18, HJ24, HIM26} calculate Bump-Friedberg integrals for some specific test vectors, while the general analytic properties of Bump-Friedberg integrals as in 
			Theorem \ref{thm:FE_n} have not been established.
		\end{itemize}
	\end{remarkl}

	%\begin{remarkl} 
		%In view of $\CF_{\overline\psi}(\phi)(x)=\CF_\psi(\phi)(-x)$ and that 
		%\[
		%\varepsilon(s, \sigma, \overline\psi) = \det(\sigma)(-1)\,\varepsilon(s, \sigma, \psi)
		%\]
		%for an admissible representation $\sigma$ of the Weil-Deligne group $W_ F'$, 
		%It is easy to show that the functional equation \eqref{eq:FE_n} in Theorem $\ref{thm:FE_n}$ can be equivalently written as 	\[\begin{aligned}	& \RZ^{\circ}(1-s,1-s',\widetilde{W},\mathcal{F}_{\psi}(\phi),\chi^{-1})  \\
			%	=  \ &  \omega_{\pi_{\lambda}}(-1)\chi(-1)^{m(n-1)}\cdot\varepsilon(s, \pi_\lambda, \psi)  \varepsilon(s', \pi_\lambda, \wedge^2\otimes \chi, \psi) \frac{\oZ(s, s', W, \phi, \chi)}{\oL(s, \pi_\lambda)\oL(s',  \pi_\lambda, \wedge^2\otimes\chi)}\\	=  \ &	\chi(-1)^{(m-1)n}\cdot\varepsilon(s, \pi_\lambda, \psi)  \varepsilon(s', \pi_\lambda, \wedge^2\otimes \chi, \psi)\cdot\RZ^{\circ}(s,s',W,\phi,\chi).\end{aligned}\]It seems that different conventions for the local $\varepsilon$-factors have been used in the literature. In this paper we stick to the convention in Tate's classical treatments \cite{T50, T79}, which in the abelian case is given by \eqref{Tate}.\end{remarkl}

 %   	\begin{remarkl} 
%	The character $\chi$ is assumed to be trivial in the previous literature. We consider the general case for later global applications. 
 %   	\end{remarkl} 
	
	\subsection{Open orbit integrals and modifying factors}
	Our proof of Theorem \ref{thm:FE_n} uses the idea introduced in \cite{LLSS23} which studies the  modifying factors for the Rankin-Selberg case and the one in \cite{JLST26} for the Jacquet-Shalika case. The strategy is to compare the Bump-Friedberg integrals of principal series representations  with the integrals over the open orbit of  $H_n$  acting on a certain variety.
	
	Such a comparison  in turn produces certain modifying factors, which  in 
	the non-archimedean case are compatible with
	the conjecture for $p$-adic L-functions given by Coates and Perrin-Riou in \cite{CPR89, C89}.  This kind of phenomenon has been observed for several families of periods (see \cite{LSS21, LLSS23, LS25}). The modifying factors for the Bump-Friedberg period obtained in Theorem \ref{thm:MF_n} below will be used to prove the period relations for critical values of standard automorphic L-functions in a future work.

	As in the Rankin-Selberg and Jacquet-Shalika cases, the comparison in the Bump-Friedberg case is carried out inductively via the theory of Godement sections.  Thus we have labeled  Theorem \ref{thm:FE_n} as $({\rm FE}_n)$ for the purpose of induction. 
	
	We  introduce an $H_n$-variety $\CX_n$ as follows. Let  $\overline{B}_n$ be the lower triangular Borel subgroup of $G_n$, and let $\CB_n:= \overline{B}_n\bsl G_n$ be the flag variety on which $G_n$ acts from the right.  
	Recall $m$ and $m'$ in \eqref{mm'}.  Put
	\be \label{spaceX}
	\CX_n:= \CB_n \times  \bk^m.
	\ee
	For convenience, from now on we write $h \in H_n$ as $h=\begin{bmatrix} h_1 \\ & h_2\end{bmatrix}$, where $h_1\in G_m$ and $h_2\in G_{m'}$, and define a right action of $H_n$ on $\bk^m$ by 
	\be\label{Hact}
	h: \bk^m \to  \bk^m,\quad v\mapsto v.h:= \begin{cases}
		vh_1, & \textrm{if }n=2m-1;\\
		vh_2, & \textrm{if }n=2m.
	\end{cases}
	\ee
	This induces a left action of $H_n$ on $\CS( \bk^m)$ by 
	\[
	h.\phi(v) := \phi(v.h),\quad h\in H_n, \ v\in  \bk^m.
	\]
	The diagonal action of $H_n$ on $\CX_n$ has a unique  open orbit, with a base point 
	\be \label{basept}
	x_n := (\overline{B}_n z_{n}, v_m), 
	\ee
	where 
	\be \label{zm}
	z_n:= \begin{bmatrix} 1_{m-1} & & w_{m-1} \\ & 1 & \\ & & 1_{m-1}\end{bmatrix}  \quad \textrm{resp.}\quad  \begin{bmatrix} 1_m & w_m \\ & 1_{m} \end{bmatrix}
	\ee
	for $n=2m-1$ resp. $2m$, and 
	\[
	v_m :=(1,1,\dots, 1)\in  \bk^m.
	\]
	Here and thereafter, $1_m$ denotes the $m\times m$ identity matrix. Moreover, the stabilizer of $x_n$ in $H_n$ is trivial. 
	
	For $s, s'\in \BC$ define a character $\eta_{n, s, s'}$  of $H_n$  by
	\be
	\eta_{n, s, s'}(h):=  |h_1 |_\bk^{s+\frac{m-m'-1}{2}} |h_2|_\bk^{s'-s-\frac{m-m'-1}{2}}.
	\ee
	Then the Bump-Friedberg integral \eqref{BFint} can be compactly written as 
	\be \label{BFint'}
	\oZ(s, s', W, \phi, \chi) = \int_{N_n\cap H_n\bsl H_n} W(\sigma_n h\sigma_n^{-1}) \phi(e_m.h) \chi(h_2) \eta_{n, s, s'}(h)\od\! h,
	\ee
	where $e_m.h$ indicates the right action of $H_n$ on $\bk^m$ given by \eqref{Hact}.
	
	We next define the open orbit integral for principal series representations. View an element $\xi=(\xi_1,\xi_2,\dots,\xi_n)\in (\widehat{\bk^\times})^n$ as a character of $\overline{B}_n$ in the obvious way, and put 
	\[
	I(\xi) : = {\rm Ind}^{G_n}_{\overline{B}_n}(\xi).
	\]
	For $f\in I(\xi)$, $\phi \in \CS(\bk^m)$ and $s, s'\in\BC$, we formally define an integral 
	\be \label{openint}
	\Lambda(s, s', f, \phi, \chi) :=  \int_{H_n} f(z_n h \sigma_n^{-1}) \phi(v_m.h)  \chi(h_2) \eta_{n, s, s'}(h) \od\! h.
	\ee 
	Put 
	\[
	\tilde\xi:=(\xi_n^{-1}, \dots, \xi_1^{-1}), 
	\]
	and for $f\in I(\xi)$ define $\tilde f \in I(\tilde\xi)$ by
	\[
	\tilde f(h): = f(w_n h^\iota),  \quad h\in G_n.
	\]

	The connected component $\CM$ of $(\widehat{\bk^\times})^{n}$ containing $\xi$ is the set of all the unramified twists of $\xi$, which  is a complex manifold
	of dimension $n$.  A standard section on $\CM$ is a family $\{ f_{\xi'}\in I(\xi')\}_{\xi' \in \CM}$ such that $f_{\xi'} |_{K_{n}}$ does not depend on $\xi'$, where $K_{n}$ is the standard maximal compact subgroup of $G_{n}$ (see Section \ref{ssec:CC}). For any $f\in I(\xi)$, there is a unique standard section $\{ f_{\xi'}\}_{\xi'\in\CM}$ such that $f_\xi = f$. 
	
	Define  
	\begin{equation}\label{hatomega}
		\widehat\Omega_\chi^n:= \Set{ (s, s',\xi ) \in \BC^2\times (\widehat{\bk^\times})^n  :  \begin{array}{l} \Re(\xi_1)<\Re(\xi_2)<\cdots < \Re(\xi_{n}), \\
				-  \Re(\xi_{m'+1}) < \Re(s)  < 1 - \Re(\xi_{m}),\\
				-2\Re(\xi_1)<\Re(s')+\Re(\chi)<1-2\Re(\xi_n)		
		\end{array} }.
	\end{equation}
	The analytic properties of the open orbit integral $\Lambda(s, s', f, \phi, \chi)$ are established in the following theorem.
	
	\begin{thml}[${\rm FE}'_n$] \label{thm:FE'_n}
		Let $\phi\in \CS(\bk^m)$. %Then the followings hold. 
		\begin{enumerate}
			\item
			For all $(s, s', \xi)\in \widehat\Omega_\chi^n$ and $f\in I(\xi)$, the following functional equation holds
			\be \label{eq:FE'}
			\begin{aligned}
				\Lambda(1-s, 1-s',  \tilde f, \hat\phi, \chi^{-1}) = c(s, \xi, \overline\psi) \prod^{m'}_{i=1} \gamma(s', \xi_i \xi_{n+1-i} \chi, \psi)\cdot  \Lambda(s, s', f,\phi,\chi),
			\end{aligned}
			\ee
			where the integrals on both sides converge absolutely, $\hat\phi$ is as in Theorem \ref{thm:FE_n}, and
			\[
			c(s, \xi, \overline\psi) :=\begin{cases} 
				\gamma(s, \xi_m, \overline\psi), & \textrm{if }n=2m-1;\\
				1, & \textrm{if }n=2m.
			\end{cases}
			\]
			\item  Let $\{f_{\xi'}\}_{\xi'\in\CM}$ be a standard section on a connected component $\CM$ of $(\widehat{\bk^\times})^n$. Then the function 
			\[
			\widehat\Omega_\chi^n \cap (\BC^2\times \CM) \to\BC, \quad (s, s', \xi') \mapsto \Lambda(s, s', f_{\xi'},\phi,\chi)
			\]
			has a meromorphic continuation to $\BC^2\times \CM$.
		\end{enumerate}
	\end{thml}
	
	Here for any $\omega \in \widehat{\bk^\times}$, the gamma factor 
	\[
	\gamma(s, \omega, \psi) = \varepsilon(s, \omega, \psi) \frac{\oL(1-s,\omega^{-1})}{\oL(s, \omega)}
	\]
	is defined as in Tate's thesis (\cite{T50, K03}) and  satisfies a functional equation 
	\be \label{Tate}
	\oZ(1-s, \omega^{-1}, \CF_\psi(\phi)) = \gamma(s, \omega, \psi) \oZ(s, \omega, \phi),\qquad\phi\in\CS(\bk),
	\ee
	where $\RZ$ indicates the Tate integral. We remark that the gamma factors $c(s,\xi,\overline{\psi})$ and $\gamma(s',\xi_i\xi_{n+1-i}\chi,\psi)$ ($1\leq i\leq m'$) in the above theorem have no pole as $(s,s',\xi)\in\widehat{\Omega}_{\chi}^n$. The gamma factors in Theorem \ref{thm:MF_n} and Theorem \ref{thm2:FE_n} below have no poles on $\Omega_{\chi}^n$.

	For $f\in I(\xi)$, denote by $W_f \in \CW(I(\xi), \psi_n)$  the Whittaker function associated to $f$ and $\psi_n$ via  the Jacquet integral 
	\[
	W_f(g) =\int_{N_n} f(ug) \overline{\psi_n}(u)\od\!u
	\]
	in the sense of holomorphic continuation (see \cite[Section 2.7]{BP21} and \cite[Theorem 15.4.1]{W92} for detailed explanations). Then 
	$\widetilde{W_f} = W_{\tilde f} \in \CW(I(\tilde\xi), \overline{\psi_n}).$
	Here and thereafter, by abuse of notation we write $W_{\tilde f}$ for the Whittaker function associated to $\tilde f$ and $\overline{\psi_n}$, which should not cause any confusion. 
	
	Define  
	\be \label{omega}
	\Omega_\chi^n:= \Set{ (s, s',\xi ) \in \BC^2\times (\widehat{\bk^\times})^n  :  \begin{array}{l} \Re(\xi_1)<\Re(\xi_2)<\cdots < \Re(\xi_{n}), \\
			-  \Re(\xi_{1}) < \Re(s)  < 1 - \Re(\xi_n),\\
			-2\Re(\xi_1)<\Re(s')+\Re(\chi)<1-2\Re(\xi_n)		
	\end{array} }.
	\ee
	The Bump-Friedberg integrals and open orbit integrals are related as follows. 
	
	\begin{thml}[${\rm MF}_n$] \label{thm:MF_n}
		For all $(s, s', \xi)\in \Omega_\chi^n$, $f\in I(\xi)$, and $\phi\in \CS(\bk^m)$,  we have that
		\[
		\begin{aligned}
			\Lambda(s, s', f,\phi,\chi)=c(\xi)\cdot\prod_{1\leq i\leq m'}\gamma(s,\xi_i,\psi)\cdot\prod_{1\leq i<j\leq n-i}\gamma(s',\xi_i\xi_j\chi,\psi)\cdot 
			\oZ(s, s', W_f, \phi, \chi),
		\end{aligned}
		\]
		where the defining integrals \eqref{openint} and \eqref{BFint'} of both sides converge absolutely and
		\[
		c(\xi):=\begin{cases}
			\chi(-1)^{\frac{m'(m'-1)}{2}}(\xi_{m+1}\xi_{m+2}\cdots\xi_n)(-1), & \text{ if }n=2m-1;\\
			\chi(-1)^{\frac{m'(m'-1)}{2}}, & \text{ if }n=2m.
		\end{cases}
		\]
	\end{thml}
	
	Note that 
	$
	\Omega^n_\chi \subset \widehat\Omega^n_\chi.
	$
	For any subset $I$ of $\BR$, write 
	\be  \label{HI}
	\CH_{I}:= \Set{ s\in \BC :   \Re(s) \in I}.
	\ee

	\begin{remarkl} \label{rmk:Omega}  For $\xi \in (\widehat{\bk^\times})^n$ define 
		\[
		\Omega_{\xi, \chi}:= \set{ (s,s') \in \BC^2 : (s, s',\xi) \in \Omega_\chi^n}.
		\]
		Note that $\Omega_{\xi,\chi}$ may be empty. It is easy to see that 
		\begin{enumerate}
			\item  $\Omega_{\tilde\xi, \chi^{-1}} = \Set{ (1-s,1-s') : (s,s')\in \Omega_{\xi, \chi}}$.
			
			\item If $I(\xi)$ is nearly tempered and $\Re(\xi_1)<\cdots<\Re(\xi_n)$,  
			% in other words \[ \frac{1}{2}\Re(\eta) -\frac{1}{4} \Re(\xi_1)<\cdots<\Re(\xi_m)< \frac{1}{2}\Re(\eta) +\frac{1}{4},  \]
			then there exists $\epsilon>0$ such that 
			\[
			(s,s')\in\CH_{(\frac{1}{4}-\epsilon, \frac{1}{4}+ \epsilon)}\times\CH_{(\frac{1}{2}-\Re(\chi)-\epsilon, \frac{1}{2}-\Re(\chi)+ \epsilon)}\ \Rightarrow \ (s,s')\in	\Omega_{\xi, \chi}.
			\]
		\end{enumerate}
	\end{remarkl}

	%	By using \cite{LLSS23} and Tate's thesis, we will first prove a weaker version of  Theorem \ref{thm:FE'_n} $({\rm FE}'_n)$ in Section \ref{sec:FE'}.  %namely within a certain domain of meromorphic continuation, 
	%  Theorem \ref{thm:FE_n} $({\rm FE}_n)$, Theorem \ref{thm:MF_n} $({\rm MF}_n)$ and the full Theorem \ref{thm:FE'_n} $({\rm FE}'_n)$ will be proved together inductively in Section \ref{sec:Ind}. 
	
	Let us  outline  the strategy of the proof. We first establish the basic analytic properties of Bump-Friedberg integrals in Section \ref{sec:analytic}. Then we reduce Theorem  \ref{thm:FE_n} to the case of principal series representations in the convergence range in Section \ref{sec:red}. %a large portion of which is parallel to the work \cite{BP21} on Asai integrals.   
	More precisely 
	we make a reduction to Theorem \ref{thm2:FE_n}, which amounts to the functional equation \eqref{eq:FE_n} for $I(\xi)$ when $(s,s',\xi)\in \Omega^n_\chi$. In this case, on both sides of \eqref{eq:FE_n} the integrals are absolutely convergent and the L-functions are holomorphic.  Theorem \ref{thm2:FE_n} will also be referred to as (${\rm FE}_n$), and at this point it is clear that 
	\[
	({\rm MF}_n) +({\rm FE}'_n) \Rightarrow ({\rm FE}_n).
	\]
	Using Tate’s thesis, Section \ref{sec:FE'} proves \eqref{eq:FE'} on $\Omega_\chi^n$, assuming absolute convergence. Applying the theory of Godement sections and this conditional functional equation, we finish the main induction step
	\[
	({\rm MF}_n) +({\rm FE}_n) \Rightarrow ({\rm MF}_{n+1}) +  ({\rm FE}'_{n+1})
	\]
	in Section \ref{sec:Ind}. %which together with Section \ref{sec:FE'} forms the most essential and technical part of the proof. 
	
	We end this Introduction with the following low rank examples, which are the starting points of the induction. We assume $n\geq 2$ in the rest of the paper.
	
	\begin{examplel}\label{example}
		\begin{enumerate}
			\item For $n=1$,  $({\rm FE}_1)$ and $({\rm FE}'_1)$ follow from Tate's thesis and $({\rm MF}_1)$ is trivial. 
			
			\item For $n=2$, $({\rm FE}_2)$, $({\rm FE}'_2)$ and $({\rm MF}_2)$ are consequences of Tate's thesis and the study of Rankin-Selberg integrals (applied to the case of $\GL_2\times \GL_1$) established in \cite{LLSS23}. 
			
			%follow from Tate's thesis while $({\rm MF}_2)$ amounts to  the Jacquet integral\[W_f(g) = \int_{N_2} f(ug) \overline\psi_2(u) \od\! u,\quad f\in I(\xi),\]which converges absolutely when $\Re(\xi_1)<\Re(\xi_2)$. 
		\end{enumerate}
	\end{examplel}

	\section{Analytic properties} \label{sec:analytic}
	
	We prove some analytic properties of local Bump-Friedberg integrals in this section. We will use some general results on Whittaker functions obtained in \cite[Sections 2.5--2.7]{BP21}, for which we refer the reader to \cite[Section 2.1]{JLST26} for a summary.

	\subsection{Preliminaries on Whittaker functions} \label{sec:WF}

	For preparations, we briefly recall some general results from \cite{BP21}. Let $G$ be a quasi-split connected reductive group over a local field $\bk$. When no confusion is possible, we will not distinguish a linear algebraic group over $\bk$ from its group of $\bk$-points. Denote by $A_G$  the maximal split torus in the center of $G$, and by $X^*(G)$ the group of algebraic characters of $G$ defined over $\bk$. Put
	\[
	\CA_G^*:=X^*(G)\otimes\BR= X^*(A_G)\otimes\BR,\quad \CA_{G,\BC}^*:=X^*(G)\otimes\BC=X^*(A_G)\otimes\BC.
	\]
	We have a natural homomorphism
	\[
	\CA_{G,\BC}^*\rightarrow \Hom(G,\BC^\times), \quad \lambda=\alpha\otimes s\mapsto \left(g\mapsto g^\lambda:=\abs{\alpha(g)}_\bk^s\right).
	\]
	Fix a Borel subgroup $B$ of $G$ with Levi decomposition $B=TN$ where $N$ is the unipotent radical and $T$ is a maximal torus. Write $A_0:=A_{T}$, $\CA_0^*:=\CA_{T}^*$. Denote by $\delta_B$ the modular character of $B$. Fix a maximal compact subgroup $K$ of $G$ such that $G=BK$. 
	
	Let $\Delta\subset X^*(A_0)$ be the set of simple roots of $A_0$ in $N$. As usual, for $\alpha\in \Delta$ denote by $\alpha^\vee$ the corresponding  coroot. Define the closed negative Weyl chamber 
	\[
	\overline{(\CA_0^*)^+}:=\set{\lambda \in \CA_0^* : \langle \lambda, \alpha^\vee\rangle \leq 0, \forall \alpha\in\Delta}.%\quad (\alpha^{\vee} \text{ indicates the coroot}).
	\]
	Let $W^G=N_G(T)/T$ be the Weyl group of $T$, where $N_G(T)$ denotes the normalizer of $T$ in $G$. For $\lambda\in \CA_0^*$, denote by $|\lambda|$ the unique element in $W^G.\lambda\cap \overline{(\CA_0^*)^+}$. Define 
	a partial order $\prec$ on $\CA_0^*$ by\footnote{The partial order here is the inverse of the one in 
\cite[Section 2.1]{BP21}. This adjustment is necessary for \cite[Proposition 2.6.1]{BP21} to hold and does not affect the conclusion of that paper.}  
	\[
	\lambda \prec \mu \textrm{\quad if and only if $\lambda-\mu = \sum_{\alpha\in\Delta} x_\alpha\alpha$ where $x_\alpha>0$ for every $\alpha\in\Delta$}.
	\]

	Fix an algebraic homomorphism $\imath:G\rightarrow \SL_k$ $(k\geq 1)$ with kernel $A_G$,   %embedding $\imath: G/A_G\hookrightarrow G_m$ for some $m \geq 1$, 
and define the log-norm 
\be \label{log-norm}
\bar\sigma(g) := \sup\left(\{1\}\cup \{\log |\imath(g)_{i,j}|_\bk   \mid  i, j =1,2,\dots, k\}\right), \quad g\in G.
\ee
	
	Let $\psi_N$ be a generic unitary character of $N$. For every $\lambda\in \CA_0^*$, let $\CC_\lambda(N\bsl G, \psi_N)$ be the LF space of Whittaker functions on $G$ defined as in \cite[2.5]{BP21}, whose precise definition will not be recalled here. We need the following estimate.
	
	\begin{leml}  \label{whit-est} (\cite[Lemma 2.5.1]{BP21}) 
		Let $\lambda\in \CA_0^*$. For all $R, d\in \R$, there exists a continuous norm $p_{R,d}$ on $\CC_\lambda(N\bsl G, \psi_N)$ such that 
		\[
		|W(tk)| \leq p_{R,d}(W) \left(\prod_{\alpha\in\Delta}(1+t^\alpha)^{-R}\right) \delta_B(t)^{1/2} t^{|\lambda|} \overline\sigma(t)^{-d}
		\]
		for every $W\in \CC_\lambda(N\bsl G, \psi_N)$, $t\in T$ and $k\in K$. 
	\end{leml}
	
	For  a standard parabolic subgroup 
	$P=MU$ of $G$, where  $U$ is the unipotent radical and $M$ is the Levi factor containing $T$,  the restriction map $X^*(M)\to X^*(T)$ induces an embedding $\CA_M^*\hookrightarrow \CA_0^*$. 
	The restriction $X^*(A_M)\to X^*(A_G)$ induces  surjections $\CA_M^*\to \CA_G^*$ and $\CA_{M,\BC}^*\to \CA_{G,\BC}^*$, whose kernels will be denoted by 
	$(\CA^G_M)^*$ and $(\CA_{M,\BC}^G)^*$ respectively. When $M=T$, we also write $(\CA^G_0)^*:=(\CA^G_T)^*$ and $(\CA^G_{0,\BC})^*:=(\CA^G_{T,\BC})^*$. For every $\mu\in (\CA^G_0)^*$, denote 
    \[
    \CU[\prec\mu]:=\set{ \lambda \in (\CA^G_{M,\BC})^* : \,  |\Re(\lambda)|\prec\mu }.
    \]

	Fix $\tau\in \Irr(M)$ that is unitarizable and tempered. For 
	$\lambda\in \CA_{M,\BC}^*$ denote by $\tau_\lambda$ the unramified twist of $\tau$ by $\lambda$. Let $\overline{P}=M\overline{U}$ be the opposite parabolic subgroup of $G$ with respect to $P$ and put
	\[
	\pi_\lambda:= \Ind^G_{\overline{P}}(\tau_\lambda) \quad \textrm{(normalized smooth induction)}.
	\]
   Suppose that we are given a Whittaker linear functional  
       \[
        0\neq \nu_{\tau,\psi}\in \Hom_{N\cap M}(\tau, \psi_N|_{N\cap M})
        \]
        which induces a  Whittaker linear functional 
	\[
	J_{ \lambda}\in \Hom_{N}(\pi_\lambda, \psi_N)
	\]
	as in  \eqref{whittaker1}. As in \eqref{whittaker2}, we have a space 
    \[
	\CW(\pi_\lambda,\psi_N):=\set{W_\varphi : \varphi\in \pi_\lambda}
	\subset \Ind_{N}^{G} \psi_N \qquad(\text{smooth induction})
\]
of Whittaker functions, equipped with the quotient topology,  where $W_{\varphi}(g)=\la J_{\lambda}, g.\varphi\ra$ for all $g\in G$.

%We equip $\CW(\pi_{\lambda},\psi_N)$ with the quotient topology of $\pi_{\lambda}$.As in \cite[2.6]{BP21}, let \[	\left\{J_\lambda\in \Hom_N(\pi_\lambda, \psi_N)\setminus\{0\}\right\}_{\lambda\in \CA_{M,\BC}^*}	\]
%	be a family of Whittaker functionals that  is holomorphic in the sense of \cite[2.3]{BP21}. For every $\lambda\in \CA_{M,\BC}^*$, by Frobenius reciprocity, $J_\lambda$ induces  a $G$-equivariant continuous linear map \[	\widetilde{J}_\lambda: \pi_\lambda \to \Ind_{N}^{G} \psi_N.
%	\]
	%where the target is the space of all smooth functions $W: G\to \BC$ such that $W(ug)= \psi_N(u)W(g)$ for any $u\in N$ and $g\in G$. 
	We recall the following result from \cite[Proposition 2.6.1 and Corollary 2.7.1]{BP21}.
	
	\begin{prpl}  \label{whit-incl}  
		Let the notation be as above.
		\begin{enumerate}
			\item For all $\lambda \in \CA_{M,\BC}^*$ and $\mu\in \CA_0^*$ such that $|\Re(\lambda)| \prec\mu$,
            \begin{equation}\label{WsubsetC}
            \CW(\pi_\lambda,\psi_N)\subset \CC_\mu(N\bsl G, \psi_N)
            \end{equation}
            and the inclusion map is continuous. 
           % the image of $\widetilde{J}_\lambda$ is contained in $\CC_\mu(N\bsl G, \psi_N)$ and the resulting linear map 	\[	\pi_\lambda \to \CC_\mu(N\bsl G, \psi_N)	\] is continuous.
			\item  Let $\mu\in (\CA^G_0)^*$. For every analytic section $\{ \varphi_\lambda\in \pi_\lambda\}_{\lambda \in \CU[\prec\mu]  }$ (see \cite[2.3]{BP21}) the  map 
			\[
			\CU[\prec\mu]\rightarrow \CC_\mu(N\bsl G, \psi_N),	\quad	\lambda \mapsto W_{\varphi_\lambda}
			\]
			is analytic. 
            \begin{comment}
			\item For every $\lambda_0\in (\CA^G_{M,\BC})^*$ and $W_0\in \CW(\pi_{\lambda_0}, \psi_N)$, there exists a family
            \[
            \left\{W_{\lambda}\in\CW(\pi_{\lambda},\psi_N)\right\}_{\lambda\in(\CA^G_{M,\BC})^*}
            \]
	%		\[
	%		(\CA^G_{M,\BC})^* \rightarrow \Ind_{N}^{G} \psi_N, \quad \lambda  \mapsto W_\lambda
	%		\]
			such that 
			\begin{itemize}
				\item for every $\mu \in \CA^*_0$, the  map %(which is well defined by \eqref{WsubsetC})
				\[
				\CU[\prec\mu] \rightarrow  \CC_\mu(N\bsl G,\psi_N),\quad \lambda  \mapsto W_\lambda 
				\]
				is analytic;
				\item $W_{\lambda_0}=W_0$. 
			\end{itemize}
             \end{comment}
		\end{enumerate}
	\end{prpl}

	\subsection{Convergence and continuity} \label{ssec:CC}

	Apply the discussion in Section \ref{sec:WF} to the upper triangular Borel subgroup $B_n$ of $G_n$. Then $\CA_0^*=\BR^n$ and the closed negative Weyl chamber is 
	\[
	\overline{(\CA_0^*)^+}=\set{ \lambda = (\lambda_1,\lambda_2,\ldots, \lambda_{n})\in \BR^{n} : \lambda_1\leq \lambda_2\leq\cdots\leq \lambda_{n}}.
	\]
	For $\lambda \in \CA_0^*$, we have $|\lambda| = (\lambda_{w(1)},\ldots, \lambda_{w(n)})$ for any permutation $w\in \frak S_{n}$ such that $\lambda_{w(1)}\leq \cdots \leq \lambda_{w(n)}$. 
	As in \eqref{minmax}, put
	\[
	\min \lambda :=\min_{i=1,2,\dots, n} \lambda_i.
	\]
	%	and also set
	%	\[
	%	\lambda_{\mathrm{odd}}:=(\lambda_1,\lambda_3,\cdots)\in\C^{\lfloor\frac{n+1}{2}\rfloor},\qquad\lambda_{\mathrm{even}}:=(\lambda_2,\lambda_4,\cdots)\in\C^{\lfloor\frac{n}{2}\rfloor}.
	%	\]
	
	We collect some more notations to be used later.  
	\begin{itemize}
		\item Let $\delta_n$ be the modular character of  $B_n=A_n N_n$, where $A_n$ is the diagonal torus and $N_n$ is the unipotent radical. Put
		\[
		\rho_n := \delta_{n}^{1/2} = \left(\frac{n-1}{2},  \frac{n-3}{2}, \ldots, \frac{1-n}{2}\right) \in \CA_{0,\BC}^*.
		\]
		%\item  Let $\overline{\frak v}_n$ be the space of strictly lower triangular matrices in $M_n$, so that $M_n  = \frak q_n \oplus \overline{\frak v}_n$. 
		\item Let $K_n$ be the standard maximal compact subgroup $\RO(n)$, $\RU(n)$ or 
		$\GL_{n}(\CO_ {\bk})$ of $G_n$, according as $\bk\cong \BR$, $\bk\cong\BC$, or $\bk$ is non-archimedean with ring of integers $\CO_ {\bk}$, respectively. 
		\item Let $P_n$ be the mirabolic subgroup of $G_n$, consisting of the elements whose last row is $e_n$. Let $U_n$ be the unipotent radical of $P_n$, and let $\overline{U}_n={}^tU_n$. Let $Z_n$ be the center of $G_n$. 
	\end{itemize}
	
	Recall that $m=\lfloor (n+1)/2\rfloor$ and $m'=\lfloor n/2\rfloor$. For $W\in \mathrm{Ind}_{N_n}^{G_n}\psi_n$ and $\phi\in \CS(\bk^m)$, we formally define the integral $\oZ(s, s', W, \phi, \chi)$ by \eqref{BFint'}. 
	Recall the notation $\CH_I$, $I\subset \BR$ in \eqref{HI}.  By a vertical strip, we mean a subset of $\BC$ of the form $\CV=\CH_I$ for a finite closed  interval $I\subset \BR$.  

 For later use, we recall the following well-known results (\cf \cite[Theorem 2.27]{F99}), which are easy consequences of the Lebesgue Dominated Convergence Theorem (\cite[Theorem 1.34]{Ru87}) and Morera's Theorem (\cite[Theorem 10.17]{Ru87}).

 \begin{leml}\label{lem:Lebesgue}
     Let $X$ be a measure space and $\Omega$ be a smooth manifold. Suppose that $f: X\times \Omega \to \C$ is a function such that $f(\cdot, z)\in L^1(X)$ for every $z\in \Omega$. Define a function $F(z):= \int_X f(x, z)\od\! x$ on $\Omega$. 
     
     \begin{enumerate}
         \item Assume that $f(x,\cdot)$ is smooth for a.e. $x\in X$, and for every nonempty compact subset $K\subset \Omega$ and every differential operator $D$ on $\Omega$ there exists 
         $f_{K, D}\in L^1(X)$ such that for every $z\in K$, $|Df(x, z)|\leq f_{K, D}(x)$ for a.e. $x\in X$. Then $F(z)$ is smooth, and for every differential operator $D$ on $\Omega$ it holds that
         \[
         DF(z) = \int_X Df(x, z)\od\!x,\quad z\in \Omega.
         \]
         
         \item Assume that $\Omega$ is a complex manifold, $f(x, \cdot)$ is holomorphic for a.e. $x\in X$, and for every nonempty compact subset $K\subset\Omega$ there exists $f_K\in L^1(X)$ such that for every $z\in K$,
         $|f(x, z)|\leq f_K(x)$ for a.e. $x\in X$. Then $F(z)$ is holomorphic, and for every holomorphic differential operator $D$ on $\Omega$, 
         \[
         DF(z)= \int_X D f(x,z)\od\!x,\quad z\in\Omega,
         \]
        namely the right hand side integral is absolutely convergent and equals the left hand side.
     \end{enumerate}
 \end{leml}

	In view of Proposition \ref{whit-incl}, we start from the following result.
	
	\begin{prpl} \label{prop:conv0} Let $\mu\in\CA_0^*$. %, $W\in \CC_\mu(N_n \bsl G_n, \psi_n)$ and $\phi\in \CS(\bk^m)$. %Then the followings hold.
			\begin{enumerate}
			    \item 
			The map
            \be\label{zetaconv}
            \begin{array}{rcl}\CH_{(-\min\mu, \infty)}\times \CH_{( -2\min\mu-\Re(\chi),\infty)}\times \CC_\mu(N_n \bsl G_n, \psi_n)\times \CS(\bk^m)&\rightarrow& \C,\\(s,s',W,\phi)&\mapsto &\oZ(s, s', W, \phi, \chi)
            \end{array}
            \end{equation}
            is well-defined by absolutely convergent integrals.\item  The map \eqref{zetaconv} is continuous, holomorphic in the first two variables, and linear in the last two variables.\item  The map \eqref{zetaconv} is  bounded on vertical strips in the following sense: 
			for all vertical strips $\CV \subset \CH_{(-\min\mu, \infty)}$ and $\CV'\subset \CH_{( -2\min\mu-\Re(\chi), \infty)}$, there exist continuous norms $p_{\CV,\CV'}$   on $\CC_\mu(N_n \bsl G_n, \psi_n)$ and  $q_{\CV,\CV'}$ on $\CS(\bk^m)$ such that 
			\[
			|\oZ(s, s', W, \phi, \chi)| \leq p_{\CV,\CV'}(W) q_{\CV,\CV'}(\phi)
			\]
			for all $(s,s',W,\phi)\in \CV\times \CV'\times \CC_\mu(N_n \bsl G_n, \psi_n)\times \CS( \bk^m)$. % In particular the family of functions \[(W, \phi)\mapsto \oZ(s, s', W, \phi, \chi)\]on $ \CC_\mu(N_n \bsl G_n, \psi_n) \times \CS(\bk^m)$ indexed by $(s,s')\in \CV\times\CV'$ is equicontinuous. 
			
		\end{enumerate}
	\end{prpl}
	
	\begin{proof}
		The proof is similar to that of \cite[Lemma 3.3.1]{BP21}. We only prove the case that $n=2m$ is even and leave aside the same proof for the odd case. Without loss of generality, we assume that $\chi$ is unitary so that $\Re(\chi)=0$. 
        
        Write $\CV=\CH_{[C,D]}$ and $\CV'=\CH_{[C',D']}$ with 
        \[
        -\min \mu <C<D\quad\textrm{and}\quad -2\min \mu <C'<D'.
        \]
                Pick a sufficiently large real number $R$ such that 
        \[
        R/m-\max\mu>D\quad\textrm{and}\quad R/m-2\max\mu>D'.
        \]
        Write $|\mu|=(|\mu|_1,\ldots,|\mu|_{n})$. By Lemma \ref{whit-est} with $d=0$, there is a continuous norm $p_{R}$ on $\CC_\mu(N_n\bsl G_n, \psi_n)$ such that 
		\[
		|W(tk)| \leq p_{R}(W) \cdot \left(\prod_{i=1}^{n-1}\left(1+\left|\frac{t_i}{t_{i+1}}\right|_\bk \right)^{-R}\right) \cdot \prod_{i=1}^n |t_i|_\bk^{|\mu|_i+\frac{n+1-2i}{2}}
		\]
        for all $t=\diag[t_1,t_2, \cdots, t_n]\in A_n$, $k\in K_n$, and $W\in \CC_\mu(N_n\bsl G_n, \psi_n)$. Define the following  continuous norm on $\CS(\bk^m)$: 
		\[
		q_R(\phi):=\sup_{a'\in A_m, k'\in K_m} (1+|a'_m|_\bk)^R |\phi(e_m a'k')|, \quad \phi\in \CS(\bk^m). 
		\]
        %by unramified twists.
		
		Using the Iwasawa decomposition $G_m=N_mA_mK_m$, we need to estimate the integral
		\[
		\int_{A_{m}K_{m}}\int_{A_mK_m}\left|W\left(J(ak,a'k')\right)\phi(e_ma'k')\right|\cdot|a|^{s-\frac{1}{2}}_{\bk}|a'|_{\bk}^{s'-s+\frac{1}{2}}\delta_m^{-1}(a)\delta_m^{-1}(a')\od\!a\od\!k\od\!a'\od\!k',
		\] 
        where $(s,s',W,\phi)\in \CV\times \CV'\times \CC_\mu(N_n \bsl G_n, \psi_n)\times \CS( \bk^m)$ with $s,s'\in \R$. 
		Write
		\[
		a=\mathrm{diag}\left[a_1,a_2,\ldots,a_m\right],\quad a'=\mathrm{diag}\left[a'_1,a'_2,\ldots,a'_m\right]\in A_m.
		\]
		Then the above integral is bounded by the product of $p_R(W)\cdot q_R(\phi)$ with 
		\[
		\begin{aligned}	\int_{A_m}\int_{A_m}\prod_{i=1}^m\left(1+\left|\frac{a_i}{a_i'}\right|_{\bk}\right)^{-R}\cdot&\prod_{i=1}^{m-1}\left(1+\left|\frac{a_i'}{a_{i+1}}\right|_{\bk}\right)^{-R}\cdot(1+|a'_m|_{\bk})^{-R}\\
			\cdot&\prod_{i=1}^m|a_i|^{s+|\mu|_{2i-1}}_{\bk}|a_i'|^{s'-s+|\mu|_{2i}}_{\bk}\od\!a\od\!a'.
		\end{aligned}
		\]
		 After the change of variables
		\[
		a_i\mapsto a_ia_{i+1}\cdots a_ma_i'a_{i+1}'\cdots a_m',\qquad a_i'\mapsto a_{i+1}a_{i+2}\cdots a_ma_i'a_{i+1}'\cdots a_m',\qquad 1\leq i\leq m,
		\]
		the above integral becomes
		\begin{equation}\label{estimateA}
			\begin{aligned}
				\int_{A_m}\int_{A_m}\prod_{i=1}^m(1+|a_i|_{\bk})^{-R}&\cdot\prod_{i=1}^m|a_i|_{\bk}^{(i-1)s'+s+|\mu|_1+|\mu|_2+\cdots+|\mu|_{2i-1}}\\
				&\cdot \prod_{i=1}^m(1+|a_i'|_{\bk})^{-R}\cdot\prod_{i=1}^m|a_i'|_{\bk}^{is'+|\mu|_1+|\mu|_2+\cdots+|\mu|_{2i}}\mathrm{d}a\mathrm{d}a'.
			\end{aligned}
		\end{equation}
		\begin{comment}
			The change of variables $a_i\mapsto a_i a_i'$, $i=1,2,\ldots, m$ in the above integral gives 
			\begin{equation}\label{estimateA}
				\begin{aligned}	\int_{A_m}\int_{A_m}\prod_{i=1}^m\left(1+|a_i|_{\bk}\right)^{-R}\cdot&\prod_{i=1}^{m-1}\left(1+\left|\frac{a_i'}{a_{i+1}a_{i+1}'}\right|_{\bk}\right)^{-R}\cdot(1+|a'_m|_{\bk})^{-R}\\
					\cdot&\prod_{i=1}^m|a_i|^{s+|\mu|_{2i-1}}_{\bk}|a_i'|^{s'+|\mu|_{2i-1}+|\mu|_{2i}}_{\bk}\od\!a\od\!a'.
				\end{aligned}
			\end{equation}
			%     Using the elementary inequality
			%    \[
			%   \prod_{i=1}^{n-1}\left(1+\left|\frac{b_i}{b_{i+1}}\right|\right)^{-R}(1+|b_n|)^{-R}\leq \prod_{i=1}^n(1+|b_i|)^{-R/n}
			%  \]
			The integrand in the first line of \eqref{estimateA} is bounded by
			\[
			\prod_{i=1}^m(1+|a_i|_{\bk})^{-R/n}\cdot\prod_{i=1}^m(1+|a_i'|_{\bk})^{-R/n}.
			\]
		\end{comment}
		
        By noting that 
		\[
		\int_{\bk^{\times}}(1+|x|_{\bk})^{-R}|x|_{\bk}^{R'}\od\!^{\times}x <\infty
		\]
		when $R>R'>0$, we find that the integrand in  \eqref{estimateA} is bounded by an integrable function that does not depend on $s\in [C,D]$ and $s'\in [C',D']$.  This implies parts (1) and (3) of the proposition. The continuity assertion of Part (2) of the proposition then follows by  the Lebesgue Dominated Convergence Theorem, and the holomorphy assertion follows by Lemma \ref{lem:Lebesgue} (and the linearity assertion is obvious).
	\end{proof}
	
	The following result gives the absolute convergence in Theorem \ref{thm:FE_n} (1). %which holds in general without assuming that $P$ is a Borel subgroup for $\bk$ non-archimedean. 
	
	\begin{corl}\label{cor:conv} Let $\pi_\lambda = \Ind^{G_n}_{\overline{P}}(\tau_\lambda)$ be given by \eqref{nt}. 
	    \begin{enumerate}
			    \item 
			The map
            \be\label{zetaconv2}
            \begin{array}{rcl}\CH_{(-\min \Re(\lambda), \infty)}\times \CH_{( -2\min\Re(\lambda)-\Re(\chi),\infty)}\times \CW(\pi_\lambda,\psi_n)\times \CS(\bk^m)&\rightarrow& \C,\\(s,s',W,\phi)&\mapsto &\oZ(s, s', W, \phi, \chi)
            \end{array}
            \end{equation}
            is well-defined by absolutely convergent integrals.\item  The map \eqref{zetaconv2} is continuous, holomorphic in the first two variables, and linear in the last two variables.\item  The map \eqref{zetaconv2} is  bounded on vertical strips in the following sense: 
			for all vertical strips $\CV \subset \CH_{(-\min \Re(\lambda), \infty)}$ and $\CV'\subset \CH_{( -2\min \Re(\lambda)-\Re(\chi), \infty)}$, there exist continuous norms $p_{\CV,\CV'}$   on $\CW(\pi_\lambda,\psi_n)$ and  $q_{\CV,\CV'}$ on $\CS(\bk^m)$ such that 
			\[
			|\oZ(s, s', W, \phi, \chi)| \leq p_{\CV,\CV'}(W) q_{\CV,\CV'}(\phi)
			\]
			for all $(s,s',W,\phi)\in \CV\times \CV'\times \CW(\pi_\lambda,\psi_n)\times \CS( \bk^m)$. % In particular the family of functions \[(W, \phi)\mapsto \oZ(s, s', W, \phi, \chi)\]on $ \CC_\mu(N_n \bsl G_n, \psi_n) \times \CS(\bk^m)$ indexed by $(s,s')\in \CV\times\CV'$ is equicontinuous. 
			
		\end{enumerate}
	\end{corl}
    
    %\label{cor:conv}
		
		%Let $\pi_\lambda = \Ind^{G_n}_{\overline{P}}(\tau_\lambda)$ be given by \eqref{nt}.  %Then we have the followings.

	\begin{proof}
		%As in the proof of \cite[Lemma 3.3.2]{BP21}, 
        In view of Proposition \ref{whit-incl} (1),  the corollary follows by applying Proposition \ref{prop:conv0} to all $\mu:=|\Re(\lambda)|-\epsilon\rho_n$ with $\epsilon>0$. % Proposition \ref{whit-incl} implies that \[\CW(\pi_\lambda, \psi_n) \subset \CC_{|\Re(\lambda)|+\eta\rho_n}(N_n\bsl G_n, \psi_n)\]and the inclusion map is continuous, from which (1) follows. Here $\CW(\pi_{\lambda},\psi_n)$ is equipped with the quotient topology from $\pi_{\lambda}$.Since\[\CH_{(-\min(|\Re(\lambda)|),\infty)}\subset\bigcup_{\eta>0}\CH_{(-\min(|\Re(\lambda)|+\eta\rho_n),\infty)},\](2) easily follows from Proposition \ref{prop:conv0} and the nearly temperedness of $\pi_{\lambda}$. %Let $\CV \subset \CH_{(-\min\Re(\lambda), \infty)}$ and $\CV'\subset \CH_{( -2\min\Re(\lambda)-\Re(\chi), \infty)}$ be vertical strips. Clearly, 
		%		\[
		%		\CV\subset\CH_{(-\min(\Re(\lambda)+\varepsilon\rho_n), \infty)},\qquad  \CV'\subset\CH_{( -2\min %(\Re(\lambda)+\varepsilon\rho_n)-\Re(\chi), \infty)}
		%		\]
		%		for sufficiently small $\varepsilon>0$. %Proposition \ref{whit-incl} implies that 
		%\[
		%\CW(\pi_\lambda, \psi_n) \subset \CC_{|\Re(\lambda)|+\varepsilon\rho_n}(N_n\bsl G_n, \psi_n)
		%\]
		%and the inclusion map is continuous, from which (1) follows. For (2), we have $|\Re(\lambda_i)|<1/4$ for all $i$ by the nearly temperedness of $\pi_{\lambda}$. 
		%  The required assertion follows easily from (1).
	\end{proof}

	\section{Reduction of $({\rm FE}_n)$} \label{sec:red}
	
	In this section we deduce Theorem \ref{thm:FE_n} from Theorem \ref{thm2:FE_n} below,  which will also be referred  to as (${\rm FE}_n$) from now on. 
	
	\begin{thml} \label{thm2:FE_n}
		For all $(s,s', \xi)\in \Omega^n_\chi$ given in \eqref{omega}, $f\in I(\xi)$ and $\phi \in \CS( \bk^m)$, it holds that 
		\begin{equation}
			\begin{aligned}
				&\ \oZ(1-s,1-s', W_{\tilde f}, \hat\phi, \chi^{-1}) \\
				= &\ \omega_{I(\xi)}(-1)^{n}\cdot\prod_{1\leq i\leq n}\gamma(s,\xi_i,\psi)\cdot \prod_{1\leq i<j \leq n} \gamma(s', \xi_i\xi_j\chi, \psi) \cdot \oZ(s,s', W_f, \phi, \chi),
			\end{aligned}
		\end{equation}
		where the integrals on both sides converge absolutely, $\omega_{I(\xi)}=\xi_1\cdots\xi_n$ is the central character of $I(\xi)$ and
		\[
		\hat\phi :=\begin{cases} \CF_\psi(\phi), & \textrm{if $n$ is even}; \\
			\CF_{\overline\psi}(\phi), & \textrm{if  $n$ is odd.}
		\end{cases}
		\]
	\end{thml}
	
	It is straightforward to verify that for all $n\geq 1$,
	\[
	({\rm MF}_n) +({\rm FE}'_n) \quad \Longrightarrow \quad ({\rm FE}_n) \quad (\text{Theorem \ref{thm2:FE_n}}).
	\]
	We will prove a weaker version of Theorem \ref{thm:FE'_n} $(\mathrm{FE}_n')$ in the next section. Theorem \ref{thm2:FE_n} $(\mathrm{FE}_n)$,   the full Theorem \ref{thm:FE'_n} $(\mathrm{FE}_n')$ and Theorem \ref{thm:MF_n} $(\mathrm{MF}_n)$ will be proved together inductively 
	in Section \ref{sec:Ind}. 

    In the rest of this section, we assume that Theorem \ref{thm2:FE_n} holds and give a proof of Theorem \ref{thm:FE_n}.
    We first make a general reduction. Fix a character $\chi$ of $\bk^\times$ and an inducing datum $(\overline P, \tau)$ as in \eqref{nt}. 
    Put
    \[
     \CM_r:=\set{\lambda\in \C^r : \max \Re(\lambda)< \min \Re(\lambda)+1/2}.
    \]
    For every nonempty open subset $\CM\subset \CM_r$, put 
    \[
    \Omega_{\CM}:=\Set{(s, s', \lambda)\in \C\times \C\times \C^r: \begin{array}{c}\lambda\in \CM, \, s\in \CH_{(-\min \Re(\lambda),1-\max\Re(\lambda))}, \\ s' \in \CH_{(-2\min\Re(\lambda)-\Re(\chi), 
    1-2\max\Re(\lambda)-\Re(\chi))}
    \end{array}},
    \]
    which is a nonempty open subset of $\C\times \C\times \C^r$. 

\begin{leml} \label{prop:nonv}
		Let $\pi\in\mathrm{Irr}_{\rm gen}(G_n)$ and assume Theorem \ref{thm:FE_n}(2). If $\RL(s',\pi,\wedge^2\otimes\chi)$ is holomorphic at $s'=s_0'$, then for every $s_0\in\C$, there exist $W\in\CW(\pi,\psi_n)$ and $\phi\in\CS(\bk^m)$ such that
    \[
    \RZ^{\circ}(s_0,s_0',W,\phi,\chi)\neq 0.
    \]
	\end{leml}
\begin{proof}
    When $\chi$ is the trivial character, this is proved by the test-vector computations in \cite[Theorem 7.9 and Proposition 7.10]{HJ24} for the archimedean case and \cite[Theorems 5.1 and 6.2(ii)]{MY13} for the non-archimedean case; see also the proof of \cite[Theorem 1.2]{Ya25}. The case of general $\chi$ can be treated by a similar test-vector argument and we omit the details.
\end{proof}
    
\begin{leml} \label{lem:red}
    Assume that there exists a nonempty connected relatively compact open subset $\CM\subset \CM_r$ such that $\eqref{eq:FE_n}$ holds when $(s, s', \lambda)\in \Omega_\CM$. Then 
    Theorem \ref{thm:FE_n} holds for $(\overline{P}, \tau)$.
\end{leml}

\begin{proof}
Part (1) of Theorem \ref{thm:FE_n} follows from Corollary \ref{cor:conv} and we prove Parts (2)--(4).

    There exist constants $u\in\C^{\times}$, $c, c'
		>0$ and a linear functional $\ell$ on $\C^r$ such that
        \[
        \omega_{\pi_{\lambda}}(-1)^{n}\varepsilon(s,\pi_{\lambda},\psi)\varepsilon(s', \pi_\lambda, \wedge^2\otimes \chi, \psi) = u\cdot e^{\ell(\lambda)} \cdot c^{s} \cdot (c')^{s'}
        \]
		for $(s,s',\lambda)\in\C\times \C\times \C^r$. Take a square root $v$ of $u$ and put
		\[
		\epsilon_{1/2}(s, s', \lambda):=v \cdot e^{\frac{\ell(\lambda)}{2}}\cdot \sqrt{c}^{s} \cdot \sqrt{c'}^{s'}, 
		\]
		so that
		\[
		\omega_{\pi_{\lambda}}(-1)^{n}\varepsilon(s,\pi_{\lambda},\psi) \varepsilon(s', \pi_\lambda, \wedge^2\otimes \chi, \psi)= \epsilon_{1/2}(s,s', \lambda)^2.
		\]

        %Define a map \[ \ell: \C\times \C\times \C^r\to \C\times \C\times \C^r, \quad (s,s',\lambda')\mapsto (s+s'-1, s-s', \lambda).\]
        Let $f\in \pi_\tau$ and $\phi \in \CS(\bk^m)$. Define
		\[
		\begin{aligned} 
		\oZ_+(t,t',\lambda)  & := \epsilon_{1/2}(\frac{1}{2}+t+t', \frac{1}{2}+t-t', \lambda) \frac{\oZ(\frac{1}{2}+t+t', \frac{1}{2}+t-t',W_{f_\lambda}, \phi,\chi)}{\RL(\frac{1}{2}+t+t',\pi_{\lambda})\oL(\frac{1}{2}+t-t', \pi_\lambda, \wedge^2\otimes\chi)}, \\
		\oZ_-(t,t',\lambda) & :=  \epsilon_{1/2}(\frac{1}{2}-t+t', \frac{1}{2}-t-t',\lambda)^{-1} \frac{\oZ(\frac{1}{2}+t-t', \frac{1}{2}+t+t', \widetilde{W_{f_\lambda}}, \hat\phi,\chi^{-1})}{\RL(\frac{1}{2}+t-t',\pi^{\vee}_{\lambda})\oL(\frac{1}{2}+t+t', \pi^{\vee}_\lambda, \wedge^2\otimes\chi^{-1})}
		\end{aligned}
		\]
		when $(t, t', \lambda) \in \C\times \C\times \C^r$ and $\Re(t)$ is sufficiently large.
By assumption \eqref{eq:FE_n} holds when $(s, s', \lambda)\in \Omega_\CM$.  Then there exists a nonempty connected open subset $\CH_{(a,b)}\times U\subset \BC\times \BC\times \BC^r$
depending on $\CM$, where $a<b$ are real numbers and $U\subset \BC\times \BC^r$ is a nonempty connected relatively compact open subset, such that $\oZ_+(t, t', \lambda)$ is holomorphic on $\CH_{(a,+\infty)}\times U$ and $\oZ_-(-t,t',\lambda)$ is holomorphic on 
$\CH_{(-\infty, b)}\times U$, and moreover 
\be \label{FE}
        \oZ_+(t, t', \lambda) =  \oZ_-(-t, t', \lambda)
        \ee
        for every $(t, t',\lambda)\in \CH_{(a,b)}\times U$. 
Hence by Lemma \ref{lem:Lebesgue} and the proof of Proposition \ref{prop:conv0}, $\oZ_\epsilon(t,t',\lambda)$  ($\epsilon =\pm$) has a holomorphic extension to $\C\times U$ such that 
\eqref{FE} holds. Moreover, by Proposition \ref{prop:conv0} the functions 
       $\oZ_\epsilon(t, t',\lambda)$ on $\C\times U$
        satisfy the conditions in \cite[Proposition 2.8.1]{BP21}, hence extend to holomorphic functions on $\C\times \C\times \C^r$ and still satisfy \eqref{FE}. 

        This proves the holomorphy assertion in Part (2), and also Part (3) of Theorem \ref{thm:FE_n}.  Let us prove the continuity assertion 
        in Part (2). Following the proof of \cite[Proposition 2.8.1]{BP21}, for any connected relatively compact open subset $U'$ of $\C\times \C^r$ containing $U$, there exist $C>0$
        and a sufficiently large integer $N\equiv 2$ mod $4$ such that the functions 
        \[
        \oZ_{\epsilon,N}(t, t',\lambda): =e^{t^N}\oZ_\epsilon(t, t', \lambda)
        \]
        on $\CH_{(C,\infty)}\times U'$  are rapidly decreasing in vertical strips in the first variable locally uniformly in the second variable (see \cite[Section 2.8]{BP21} for the precise definition). 
        By Cauchy's integration formula, 
        \be \label{Cauchy}
        \oZ_{\epsilon,N}(t, t', \lambda)= \frac{1}{2\pi}\left(\int^\infty_{-\infty}\frac{\oZ_{\epsilon,N}(D+{\rm i}x, t',\lambda)}{D+{\rm i}x-t}\od\!x + \int^\infty_{-\infty}\frac{\oZ_{-\epsilon,N}(D+{\rm i}x, t',\lambda)}{D+{\rm i}x+t}\od\!x\right)
        \ee
        for every $D>C$ and $(t, t',\lambda)\in \CH_{(-D, D)}\times U'$, where ${\rm i}:=\sqrt{-1}$. The continuity assertion in Part (2) of Theorem \ref{thm:FE_n} follows by \eqref{Cauchy}, Proposition \ref{prop:conv0} and the continuity of the map
        \[
        \CU[\prec\mu]\times \pi_\tau \to \CC_\mu(N_n\bs G_n, \psi_n),\quad (\lambda, f)\mapsto W_{f_\lambda}
        \]
        for every $\mu\in (\CA^{G_n}_0)^*$, where $\C^r$ is identified with $\CA_{M,\C}^*$ in the obvious way. Writing \(\lambda=\lambda^0+u_\lambda(1,\ldots,1)\) with \(\sum_i n_i\lambda_i^0=0\), the assertion for general \(\lambda\) follows by unramified twisting and the substitution \((s,s')\mapsto(s+u_\lambda,s'+2u_\lambda)\); see \cite[Lemma 3.5.4 and Section 3.10]{BP21} for more details.

        For every $(s_0,s_0')\in\C^2$, since $-2\min\Re(\lambda)<1-2\max\Re(\lambda)$, at least one of $\RL(s',\pi_{\lambda},\wedge^2\otimes\chi)$ and $\RL(1-s',\pi_{\lambda}^{\vee},\wedge^2\otimes\chi^{-1})$ is holomorphic at $s'=s_0'$. Applying Lemma \ref{prop:nonv} on \eqref{eq:FE_n} gives Part (4) of Theorem \ref{thm:FE_n}.
\end{proof}

Assuming Theorem \ref{thm2:FE_n}, we now prove Theorem \ref{thm:FE_n} for an arbitrary inducing datum $(\overline{P}, \tau)$.
By Lemma \ref{lem:red}, it is clear that Theorem \ref{thm:FE_n} holds for principal series representations. Put 
\[
\CM:=\Set{\lambda=(\lambda_1,\lambda_2,\ldots,\lambda_r)\in\C^r: \abs{\lambda_i}<\frac{1}{8}, \, i=1,2,\ldots, r},
\]
so that $\pi_\lambda$ is nearly tempered for $\lambda\in \CM$. By the assumption on $\tau$ and the classification of tempered representations of general linear groups 
(see \cite{Z80} for the non-archimedean case), $\pi_\lambda$ is isomorphic to a quotient representation of a principal series representation $I(\xi)$. Since $\pi_\lambda$ is irreducible,  
$\pi_\lambda^\vee$ is isomorphic to a quotient representation of $I(\tilde\xi)$.   
It follows that
\[  %\be\label{eq:gamma}
\gamma(s, \pi_\lambda, \psi) =\gamma(s, I(\xi), \psi),\qquad
\gamma(s', \pi_\lambda, \wedge^2\otimes \chi, \psi) =\gamma(s', I(\xi), \wedge^2\otimes\chi, \psi).
 \]
 Thus \eqref{eq:FE_n} holds when $(s, s',\lambda)\in \Omega_\CM$. By Lemma \ref{lem:red} again, Theorem \ref{thm:FE_n} holds for $(\overline P, \tau)$.

	\section{Open orbit integrals
		%Proof of $({\rm FE}_n')$
	} \label{sec:FE'}
	
	%In this section we prove a weaker version of 
	%Theorem \ref{thm:FE'_n} $({\rm FE}_n')$. %within a certain domain of meromorphic continuation. 
	%To prove the absolute convergence and meromorphic continuation of open orbit integrals, we use the results for Rankin-Selberg integrals in \cite{LLSS23}. 
    In this section we prove \eqref{eq:FE'} on $\Omega_\chi^n$, assuming that the integrals on both sides converge absolutely. This convergence will be established as part of the induction in Section \ref{sec:conv}.
    To prove the functional equation,  the basic  idea is to apply Tate's thesis \cite{T50} for a torus in $H_n' \cap \overline{B}_n$ ($H_n':=\sigma_ nH_n\sigma_n^{-1}$).  We consider the even and odd cases separately.

	\subsection{The  even case} Assume that $n=2m$. We need to show $\eqref{eq:FE'}$, that is
	\[
	\Lambda(1-s, 1-s',  \tilde f, \CF_\psi(\phi), \chi^{-1}) = \prod^m_{i=1} \gamma(s', \xi_i \xi_{n+1-i} \chi, \psi)\cdot  \Lambda(s, s', f,\phi,\chi),
	\]
	where $(s, s')\in \Omega_{\xi, \chi}$.   By definition, 
	\be \label{Lambda1}
	\begin{aligned}
		& \Lambda(1-s, 1-s',  \tilde f, \CF_\psi(\phi), \chi^{-1})  \\
		= \ & \int_{H_{n}} f(w_{n}  z_{n}^\iota  h^\iota \sigma_{n}^{-1}) \CF_\psi(\phi)(v_mh_2) \chi^{-1}(h_2) \eta_{n, 1-s, 1-s'}(h)\od\! h \\
		= \ & \int_{H_{n}}f(w_{n} z_{n}^\iota h \sigma_{n}^{-1})\CF_\psi(\phi)(v_m h_2^\iota) \chi(h_2) \eta_{n, s, s'-1}(h)\od\! h \\
		= \ & \int_{H_{n}} f(w_{n} z_{n}^\iota h \sigma_{n}^{-1}) \CF_\psi( h.\phi)(v_m) \chi(h_2) \eta_{n, s, s'}(h)\od\! h,
	\end{aligned}
	\ee
	where we have used the elementary fact that 
	\[
	\CF_\psi(\phi)(v h_2^\iota) = |h_2|_\bk \CF_\psi(\phi(\cdot \, h_2))(v),\quad  h_2\in G_m, \ v\in  \bk^m.
	\]
	
	We compute that 
	\be \label{wz}
	w_{n} z_{n}^\iota =  \begin{bmatrix} 1_m \\  -w_m & 1_m\end{bmatrix} z_{n}\tau_{n},
	\quad 
	\textrm{where}\quad
	\tau_{n}:=\begin{bmatrix} -1_m \\ & 1_m\end{bmatrix}\in H_{n}.
	\ee
	Recall that $A_m$ is  the diagonal maximal torus in $G_m$.  Put
	\[
	A_m^\dag := \Set{a^\dag : a\in A_m}, \quad \textrm{where} \quad a^\dag:=\begin{bmatrix} a \\ &  w_m a w_m\end{bmatrix}. 
	\]
	Write \eqref{Lambda1} as an iterated integral  $\int_{ A_m^\dag\bsl H_{n}} \int_{A_{m}^\dag}$. For $a = \diag\left[a_1, a_2,\dots, a_m\right]\in A_m$ and $h\in H_n$,
	using \eqref{wz} we find that 
	\[
	\begin{aligned} 
		& f(w_{n} z_{n}^\iota  a^\dag h \sigma_{n}^{-1}) \CF_\psi( a^\dag h.\phi)(v_m) \chi( (a^\dag h)_2) \eta_{n,s, s'}(a^\dag h) \\
		= \ & \prod^m_{i=1}(\xi_i \xi_{n+1-i}\chi)(a_i)|a_i|_\bk^{s'-1}  \cdot f(z_{n} \tau_{n} h \sigma_{n}^{-1}) \CF_\psi( h.\phi)(a_m^{-1},\dots, a_2^{-1}, a_1^{-1}) \chi(h_2) \eta_{n, s, s'}(h).
	\end{aligned}
	\]
	By the change of variable $a\mapsto a^{-1}$ and Tate's thesis, it follows that
	\[
	\begin{aligned}
		& \int_{A_m^\dag}  f(w_{n} z_{n}^\iota  a^\dag h \sigma_{n}^{-1}) \CF_\psi( a^\dag h.\phi)(v_m) \chi( (a^\dag h)_2) \eta_{n, s, s'}(a^\dag h)  \od\! a^\dag \\
		= \  & \prod^m_{i=1} \gamma(s', \xi_i \xi_{n+1-i}\chi, \psi)  \cdot \int_{A_m^\dag}\prod^m_{i=1}(\xi_i \xi_{n+1-i}\chi)(a_i)|a_i|_\bk^{s'}  f( z_{n} \tau_{n} h \sigma_{n}^{-1}) \phi(v_m.a^\dag h)\chi(h_2) \eta_{n, s, s'}(h) \od\! a^\dag \\
		= \ &  \prod^m_{i=1} \gamma(s', \xi_i \xi_{n+1-i}\chi, \psi)  \cdot \int_{A_m^\dag}f( z_{n} \tau_{n}  a^\dag h \sigma_{n}^{-1}) \phi(v_m.a^\dag h)\chi( (a^\dag h)_2) \eta_{n, s, s'}(a^\dag h) \od\! a^\dag,
	\end{aligned}
	\]
	where the integrals  converge absolutely. 
	
	The outer integral over  $h\in A_m^\dag \bsl H_{n}$  gives that 
	\[
	\begin{aligned}
		&  \Lambda(1-s, 1-s',  \tilde f, \CF_\psi(\phi), \chi^{-1})  \\
		= \ &   \prod^m_{i=1} \gamma(s', \xi_i \xi_{n+1-i}\chi, \psi)  \cdot \int_{H_{n}} f(z_{n}\tau_{n} h \sigma_{n}^{-1}) \phi(v_m.h) \chi(h_2) \eta_{n, s, s'}(h)\od\! h \\
		=\  &   \prod^m_{i=1} \gamma(s', \xi_i \xi_{n+1-i}\chi, \psi)  \cdot  \Lambda(s, s', f, \phi, \chi),
	\end{aligned}
	\]
	where we change the variable $h\mapsto \tau_{n} h$ in the last step.

	This proves \eqref{eq:FE'} in the even case.

	\subsection{The  odd case} Assume that $n =2m-1$.  In this case  $\eqref{eq:FE'}$ is 
	\[
	\Lambda(1-s, 1-s', \tilde f,  \CF_{\overline\psi}(\phi), \chi^{-1}) = \gamma(s, \xi_m, \overline\psi)  \prod^{m-1}_{i=1} \gamma(s', \xi_i \xi_{n+1-i} \chi, \psi)\cdot  \Lambda(s, s', f,\phi,\chi),
	\]
	where $(s,s')\in  \Omega_{\xi,\chi}$.  We have that 
	\be \label{Lambda2}
	\begin{aligned}
		& \Lambda(1-s, 1-s', \tilde f, \CF_{\overline\psi}(\phi), \chi^{-1}) \\
		=\, & \int_{H_{n}} f(w_{n}  z_{n}^\iota h^\iota \sigma_{n}^{-1}) \CF_{\overline\psi}( \phi)(v_m h_1) \chi^{-1}(h_2) \eta_{n, 1-s, 1-s'}(h)\od\! h\\
		= \, & \int_{H_{n}}  f(w_{n}  z_{n}^\iota h \sigma_{n}^{-1}) \CF_{\overline\psi}( \phi)(v_m h_1^\iota) \chi(h_2) \eta_{n, s-1, s'-1}(h)\od\! h \\
		= \, & \int_{H_{n}}  f(w_{n}  z_{n}^\iota h \sigma_{n}^{-1}) \CF_{\overline\psi}( h.\phi)(v_m) \chi(h_2) \eta_{n, s, s'}(h)\od\! h.
	\end{aligned}
	\ee
	We compute that 
	\be \label{wz'}
	w_{n} z_{n}^\iota = \begin{bmatrix} 1_{m-1} \\ & 1 \\ -w_{m-1} & & 1_{m-1}\end{bmatrix} z_{n} \tau_{n},
	\ee
	where
	\[
	\tau_{n}:= \begin{bmatrix} -1_{m-1} \\ & 1_m\end{bmatrix}\in H_{n}.
	\]
	Define the diagonal torus 
	\[
	A_{m}^\ddag:= \set{a^\ddag : a\in A_{m}}, 
	\]
	where for $a= {\rm diag}\left[a_1, a_2, \dots, a_m\right]\in A_m$ we put 
	\[
	a^\ddag:=\left[\begin{smallmatrix} a_1  \\ & \ddots \\ & & a_{m-1} \\ & & & a_m \\ & & & & a_{m-1} \\ & & & & & \ddots  \\ & & & &  & & a_1 \end{smallmatrix}\right].
	\]
	As in the even case, write \eqref{Lambda2} as an iterated integral $\int_{A_{m}^\ddag \bsl H_{n}}\int_{A_{m}^\ddag}$. 
	For $a={\rm diag}\left[a_1, a_2,\dots, a_{m}\right]\in A_{m}$ and $h\in H_n$, using \eqref{wz'}  we find that
	\[
	\begin{aligned}
		& f(w_n  z_n^\iota a^\ddag h \sigma_{n}^{-1}) \CF_{\overline\psi}( a^\ddag h.\phi)(v_m) \chi((a^\ddag h)_2) \eta_{n, s, s'}(a^\ddag h) \\
		= \ & \xi_m(a_m)|a_m|_\bk^{s-1} \prod^{m-1}_{i=1} (\xi_i \xi_{n+1-i}\chi)(a_i) |a_i|_\bk^{s'-1} \cdot  f(z_n  \tau_{n} h \sigma_{n}^{-1}) \CF_{\overline\psi}( h.\phi)(a_1^{-1}, a_2^{-1}, \dots, a_{m}^{-1}) \chi(h_2) \eta_{n, s, s'}(h).
	\end{aligned}
	\] 
	By the change of variable $a\mapsto a^{-1}$ and Tate's thesis, 
	\[
	\begin{aligned}
		&  \int_{A_{m}^\ddag}  f(w_{n}  z_{n}^\iota a^\ddag h \sigma_{n}^{-1}) \CF_{\overline\psi}( a^\ddag h.\phi)(v_m) \chi((a^\ddag h)_2) \eta_{n, s, s'}(a^\ddag h) \od\! a^\ddag\\
		= \ &   \gamma(s, \xi_m, \overline\psi) \prod^{m-1}_{i=1} \gamma(s', \xi_i \xi_{n+1-i}\chi, \psi) \cdot\int_{A_{m}^\ddag} \xi_m(a_m) |a_m|_\bk^{s}\prod_{i=1}^{m-1} (\xi_i \xi_{n+1-i}\chi)(a_i) |a_i|_\bk^{s'}  
		\\  &\qquad\qquad \cdot f(z_{n} \tau_{n}  h \sigma_{n}^{-1})    h.\phi(-a_1, \dots, -a_{m-1}, a_m)  \chi(h_2) \eta_{n, s, s'}(h)\od\! a^\ddag  \\
		= \ &  \gamma(s, \xi_m, \overline\psi) \prod^{m-1}_{i=1} \gamma(s', \xi_i \xi_{n+1-i}\chi, \psi) \cdot \int_{A_{m}^\ddag} f(z_{n}  \tau_{n} a^\ddag h \sigma_{n}^{-1})\phi(v_m.\tau_{n}a^\ddag  h)  \chi((a^\ddag h)_2) \eta_{n, s, s'}(a^\ddag h)\od\! a^\ddag,
	\end{aligned}
	\]
	where the integrals  converge absolutely. 
	
	The outer integral over $A_{m}^\ddag \bsl H_{n}$ 
	gives that 
	\[
	\begin{aligned}
		&  \Lambda(1-s, 1-s',  \tilde f, \CF_{\overline \psi}(\phi), \chi^{-1})  \\
		=\  &   \gamma(s, \xi_m, \overline\psi) \prod^{m-1}_{i=1} \gamma(s', \xi_i \xi_{n+1-i}\chi, \psi)    \cdot \int_{H_{n}} f(z_{n}\tau_{n} h \sigma_{n}^{-1}) \phi(v_m.\tau_{n} h) \chi(h_2) \eta_{n, s, s'}(h)\od\! h \\
		=\  &  \gamma(s, \xi_m, \overline\psi)  \prod^{m-1}_{i=1} \gamma(s', \xi_i \xi_{n+1-i}\chi, \psi)  \cdot  \Lambda(s, s', f, \phi, \chi),
	\end{aligned}
	\]
	where we change the variable $h\mapsto \tau_{n} h$ in the last step. 
	
	This finishes the proof of \eqref{eq:FE'} in the odd case.

	\section{Inductions} \label{sec:Ind}
	
	In this section we  will show that 
	\[
	({\rm MF}_{n})+ ({\rm FE}_{n}) \Rightarrow ({\rm MF}_{n+1}),
	\]
    which, together with Section \ref{sec:FE'} and the convergence and continuation arguments deferred to Section \ref{sec:conv}, yields $(\mathrm{FE}'_{n+1})$. In view of the discussions in Section \ref{sec:red}, this will finish the inductive proof of 
	Theorems \ref{thm:FE_n}, \ref{thm:MF_n} and \ref{thm:FE'_n}. 
	
	The basic idea is to apply the theory of Godement sections to both sides of the functional equation (${\rm MF}_{n+1}$) and perform inductions. It turns out that  the formal  calculations are rather complicated and require manipulating different base points for the  unique open $H_n$-orbit in $\CX_n$.  
	
	A similar strategy has been applied in \cite{LLSS23, JLST26, LS25} for the study of modifying factors for the Rankin-Selberg, Jacquet-Shalika and Friedberg-Jacquet integrals, which leads to explicit recurrence relations in the first two cases.

	\subsection{Godement sections} Assume that $({\rm MF}_{n})$ and  $({\rm FE}_{n})$ hold, and that 
	\[
	\xi = (\xi_1,\xi_2,\dots, \xi_n) \in (\widehat{\bk^\times})^n,\quad \xi' = (\xi_1, \xi_2, \dots, \xi_n, \xi_{n+1})\in (\widehat{\bk^\times})^{n+1}. 
	\]
	We need to show that $({\rm MF}_{n+1})$ holds for $I(\xi')$, that is,  
	\be \label{MFn+1}
	\begin{aligned}
		&\Lambda_{n+1}(s,s', f', \phi, \chi ) \\ =\ & c(\xi')\cdot\prod_{1\leq i \leq \lceil n/2\rceil} \gamma(s, \xi_i ,\psi) \cdot  \prod_{1\leq i <j \leq n+1-i} \gamma(s', \xi_i \xi_j \chi,\psi) \cdot
		\oZ_{n+1}(s, s', W_{f'}, \phi, \chi)
	\end{aligned}
	\ee
	where $(s, s', \xi') \in \Omega_\chi^{n+1}$, $f' \in I(\xi')$ and $\phi \in \CS(\bk^{\lfloor n/2\rfloor+1})$, and the integrals of both sides converge absolutely. Here and henceforth, for the sake of clarity we add the subscript `$n+1$' (resp. `$n$') for $\RZ$ and $\Lambda$ to indicate the integrals for $H_{n+1}$ (resp. $H_n$). Note that 
	$(s, s', \xi')\in \Omega_\chi^{n+1}$ implies that $(s, s', \xi) \in \Omega_\chi^n$.

%	We first observe that, by the absolute convergence in Theorem \ref{thm:FE_n} (1), Proposition \ref{openintegralconv} and the uniqueness of meromorphic continuation, it suffices to prove \eqref{MFn+1}
%	when $(s,s',\xi)\in \Omega_\chi^n$ and $\Re(\xi_{n+1})$ is sufficiently large. 

We first prove \eqref{MFn+1} when $(s,s',\xi)\in\Omega_\chi^n$ and $\Re(\xi_{n+1})$ is sufficiently large. The extension to $(s, s', \xi')\in\Omega_\chi^{n+1}$, together with the absolute convergence and meromorphic continuation of the open orbit integrals, will be proved in Section \ref{sec:conv}.

	As mentioned above, the method is to use Godement sections, for which we recall some basic results from \cite{J09}. 
	For $f\in I(\xi)$ and $\Phi \in \CS( \bk^{n\times (n+1)})$, set
	\be\label{gs}
	{\rm g}^+_{\Phi, f, \xi'}(g') :=    \xi_{n+1}( g') | g'|_\bk^{\frac{n}{2}} 
	\int_{G_n} \Phi([g \mid 0]g') f(g^{-1}) \xi_{n+1}( g ) |   g|_\bk^{\frac{n+1}{2}}\od\!g,
	\ee
	where $g' \in G_{n+1}$ and $0$ indicates the zero vector in $ \bk^{n\times 1}$. This defines an element of $I(\xi')$  when the integral converges absolutely.  Let 
	\[
	\CY_n:=\Set{ Y\in  \bk^{n\times (n+1)} : {\rm rank}\, Y = n }.
	\]
	As in \cite[Section 7.2]{J09}, there are natural left and right actions of $G_{n+1}$ and $G_n$ on $\CS( \bk^{n\times (n+1)})$ respectively, denoted by 
	\[
	g'.\Phi.g(Y) := \Phi(g Y g'), \quad g'\in G_{n+1}, \ g\in G_n, \  Y\in  \bk^{n\times (n+1)},
	\]
	which clearly  preserve $\CS(\CY_n)$.

	\begin{prpl} \label{prop:gs}
		\begin{enumerate}
			\item If $\Re(\xi_{n+1}) > \Re(\xi_i) - 1$, $i=1,2,\dots, n$ or $\Phi \in \CS(\CY_n)$, then \eqref{gs} converges absolutely.  In this case if $f' = {\rm g}^+_{\Phi, f, \xi'}\in I(\xi')$, then for every $g'\in G_{n+1}$,
			\be \label{gsW}
			\begin{aligned}
				W_{f'}(g')   = \xi_{n+1}( g') | g'|_\bk^{\frac{n}{2}} \int_{G_n}&\int_{ \bk^{n}}\Phi(g[1_n \mid  {}^tz]g')\overline\psi(e_n {}^tz) W_f(g^{-1}) \xi_{n+1}(g) | g|_\bk^{\frac{n+1}{2}}\od\! z\od\! g.
			\end{aligned}
			\ee
			Here the integral over $z$ is taken first, and the resulting integral over $G_n$ converges absolutely.
			\item $I(\xi')$ is spanned by the functions 
			${\rm g}^+_{\Phi, f, \xi'}$ with $f\in I(\xi)$ and $\Phi \in \CS(\CY_n)$. 
		\end{enumerate}
	\end{prpl}

\begin{proof}
    	In the archimedean case, the proposition is a consequence of  Propositions 7.1 and 7.2  in \cite{J09} and the non-archimedean case follows by the analogous argument. 
\end{proof}

	\begin{comment}
		\subsubsection{$G_m \to G_m$}  For $f\in I(\xi)$ and $\Phi \in \CS(M_m)$, set
		\be \label{gs'}
		{\rm g}^\circ_{\Phi, f, \xi'}(h) := \int_{G_m} f(hh_1) \Phi(h_1) \xi_{m+1}(h_1) |h_1|_ F^{\frac{m-1}{2}}\od\! h_1, \quad h\in G_m. 
		\ee
		This defines an element of $I(\xi)$ if the integral converges absolutely. 
		We have the following by \cite[Proposition 2.4]{LLSS23}, \cite[Proposition 3.2]{IM22} and the Dixmier-Malliavin theorem. 
		
		\begin{prpl} \label{prop:gs'}
			\begin{enumerate}
				\item  If $\Re(\xi_{m+1})> - \Re(\xi_i)$, $i=1,2,\dots, m$ or $\Phi\in \CS(G_m)$, then \eqref{gs'}  converges absolutely. In this case if $f' = {\rm g}^\circ_{\Phi, f, \xi'}$, then 
				\[
				W_{f'}(h) = \int_{G_m} W_f(h h_1) \Phi(h_1) \xi_{m+1}(h_1) |h_1|_ F^{\frac{m-1}{2}}\od\! h_1, 
				\]
				where the integral converges absolutely.
				\item  $I(\xi)$ is spanned by the functions ${\rm g}^\circ_{\Phi, f, \xi'}$ with 
				$f\in I(\xi)$ and $\Phi\in \CS(G_m)$. 
			\end{enumerate}
		\end{prpl}
	\end{comment}
	
	To prove \eqref{MFn+1}, by Proposition \ref{prop:gs} (2) we may assume that 
	\be \label{f'gs}
	f' = {\rm g}^+_{\Phi, f, \xi'},\quad \textrm{where}\quad f \in I(\xi), \quad  \Phi\in \CS(\CY_n).
	\ee
	We will discuss the  odd and even cases for $n$ separately. 
	
	To ease the notation, for a subgroup $\CG$ of $G_n$ put 
	\[
	\CG^+:=\set{ g^+ : g \in \CG} \subset G_{n+1},
	\]
	where for $g\in G_n$ we write 
	\[
	g^+ := \begin{bmatrix} g  \\ &1\end{bmatrix} \in G_{n+1}.
	\]

	\subsection{The case $G_{2m-1}\to G_{2m}$} Assume that $n=2m-1$ is odd. 
	We need to prove \eqref{MFn+1} when $(s,s',\xi)\in \Omega^n_\chi$ and $\Re(\xi_{n+1})$ is sufficiently large, where $f' = {\rm g}^+_{\Phi, f, \xi'}$ as in \eqref{gs}. As is standard, we need to justify the absolute convergence and change of order of certain multiple integrals in our calculation. 
	
	\subsubsection{$\oZ$-side} \label{sec:oddZ} We start from  $\oZ_{n+1}(s, s', W_{f'}, \phi, \chi)$.  Define a  subgroup $R_m$ of $G_m$ by
	\begin{equation}\label{Rm}
		R_m:=\Set{  \begin{bmatrix} 1_{m-1} \\  v & a \end{bmatrix} : a\in \bk^\times,  v \in  \bk^{m-1} }.
	\end{equation}
	Then the multiplication map 
	\[
	N_{m-1}^+ \bsl G_{m-1}^+ \times R_m \to  N_m \bsl G_m
	\]
	is an embedding with open dense image. Note that in this case  for the permutation matrices in \eqref{sigmam} we have $\sigma_{n+1} = \sigma_{n}^+$. Hence if we write 
	\[
	r' : = J(1_m, r),\quad r\in R_m,
	\]
	where $J$ is the map \eqref{Jmap}, then 
	\[
	\begin{aligned}
		&\oZ_{n+1}(s, s', W_{f'}, \phi, \chi)\\
		=&\int_{R_m} \int_{N_n\cap H_n \bsl H_n} W_{f'}( (\sigma_n h \sigma_n^{-1})^+  r') \phi(e_m r) |h_1|_\bk^{s-\frac{1}{2}} |h_2^+|_\bk^{s'-s-\frac{1}{2}}|r|_{\bk}^{s'-s+\frac{1}{2}} \chi(h_2^+r)\od\! h \od\! r.
	\end{aligned}
	\]
	
	For $h\in H_n$ and $r\in R_m$, by Proposition \ref{prop:gs} we have 
	\be \label{whit}
	\begin{aligned}
		W_{f'}((\sigma_n h\sigma_n^{-1})^+ r') =&\, \xi_{n+1}(h^+ r') |h^+r'|_\bk^{\frac{n}{2}}\int_{G_n}\int_{\bk^n} \Phi(g[ \sigma_n h\sigma_n^{-1} \mid {}^tz] r') \overline\psi(e_n\, {}^tz) \\
		& \qquad \qquad W_f(g^{-1})  \xi_{n+1}(g)|g|_\bk^{\frac{n+1}{2}}\od\!z\od\! g.
	\end{aligned}
	\ee 
	For $g\in G_n$ and $r\in R_m$, introduce a function $\Phi_{g, r} \in \CS(\bk^n)$ by 
	\[
	\Phi_{g, r}(z):=\Phi(g [1_n \mid \sigma_n {}^t z] r'),\quad z\in \bk^n.
	\]
	Write $z=(z_1, z_2)$, where $z_1\in \bk^m$, $z_2\in \bk^{m-1}$, and for $i=1,2$ write $\CF_{\psi'}^i$ for the partial Fourier transform with respect to the variable 
	$z_i$ and a nontrivial additive character $\psi'$ of $\bk$.  
	Then $\CF_{\psi'} = \CF^1_{\psi'}\circ \CF^2_{\psi'} = \CF^2_{\psi'} \circ \CF^1_{\psi'}$ on $\CS(\bk^n)$. 
	By change of variables $g\mapsto g(\sigma_n h^{-1}\sigma_n^{-1})$ and $z\mapsto z\, {}^t(\sigma_n h)$ in \eqref{whit}, and noting that 
	\[
	e_n \sigma_n = (e_m, 0),\quad \textrm{where} \ e_m \in \bk^m, \ 0 \in \bk^{m-1}, 
	\]
	we find that 
	\[
	\begin{aligned}
		W_{f'}((\sigma_n h\sigma_n^{-1})^+r') = |h|_\bk^{\frac{1}{2}}\xi_{n+1}(r) |r|_\bk^{\frac{n}{2}}
		\int_{G_n} \CF_{\overline\psi}(\Phi_{g, r}) (e_m h_1, 0) W_f( \sigma_n h \sigma_n^{-1} g^{-1})\xi_{n+1}(g) |g|_\bk^{\frac{n+1}{2}}\od\! g. 
	\end{aligned}
	\]
	By Lemma \ref{lem:conv} below and Fubini's Theorem, we obtain the recurrence relation 
	\be \label{rec:even}
	\begin{aligned}
		& \oZ_{n+1}(s, s', W_{f'}, \phi,\chi) \\
		=& \, \int_{R_m}\int_{G_n} 
		\int_{N_n\cap H_n\bsl H_n} \phi(e_m r) (\xi_{n+1}\chi)(r)|r|_\bk^{s'-s+\frac{n+1}{2}} 
		\xi_{n+1}(g)|g|_\bk^{\frac{n+1}{2}} \\
		& \qquad  \cdot W_{g^{-1}.f}(\sigma_n h \sigma_n^{-1}) \CF_{\overline\psi}(\Phi_{g,r})(e_m h_1, 0)  |h_1|_\bk^{s} |h_2|_\bk^{s'-s}\chi(h_2)\od\! h \od\! g \od\! r  \\
		=&\, \int_{R_m}\int_{G_n} \phi(e_m r) (\xi_{n+1}\chi)(r)|r|_\bk^{s'-s+\frac{n+1}{2}} 
		\xi_{n+1}(g)|g|_\bk^{\frac{n+1}{2}} \\
		&\qquad \cdot  \oZ_n(s, s',  W_{g^{-1}.f}, \CF_{\overline\psi}(\Phi_{g,r})(\cdot, 0),\chi) \od\! g\od\! r.
	\end{aligned}
	\ee
	
	\begin{leml} \label{lem:conv}
		The multiple integral \eqref{rec:even} converges absolutely when $(s,s',\xi)\in \Omega^n_\chi$ and $\Re(\xi_{n+1})$ is sufficiently large. 
	\end{leml}
	
	\begin{proof}
		\begin{comment}
			Assume $\Re(\xi_{n+1})$ is sufficiently large. For $\Phi\in\CS(\bk^{n\times(n+1)})$, define $\Phi_{\phi}\in\CS(\bk^{n\times(n+1)})$ by
			\[
			\Phi_{\phi}(Z):=\int_{R_m}\Phi(Zr')\phi(e_mr)(\xi_{n+1}\chi)(r)|r|_{\bk}^{s'-s+\frac{n+1}{2}}\od\!r
			\]
			for $Z\in\bk^{n\times(n+1)}$. Without losing generality, assume that $\Phi_{\phi}\left(\left[\begin{array}{c|c}
				X & {^tz}
			\end{array}\right]\right)=\Phi'(X)\phi'(z)$ holds with $X\in\bk^{n\times n}$ and $z\in\bk^n$ for some $\Phi'\in\CS(\bk^{n\times n})$ and $\phi'\in\CS(\bk^n)$. Define $\Phi_{\phi,g}\in\CS(\bk^n)$ by
			\[
			\Phi_{\phi,g}(z):=\Phi_{\phi}\left(g\left[\begin{array}{c|c}
				1_n & \sigma_n{^tz}
			\end{array}\right]\right),\quad z\in \bk^n.
			\]
			Then
			\[
			\int_{R_m}\mathcal{F}_{\overline{\psi}}(\Phi_{g,r})(z)\phi(e_m r) (\xi_{n+1}\chi)(r)|r|_\bk^{s'-s+\frac{n+1}{2}} \od\!r=\mathcal{F}_{\overline{\psi}}(\Phi_{\phi,g})(z)=\Phi'(g)\mathcal{F}_{\overline{\psi}}(\phi')(zg^{-1}\sigma_n^{-1})|g|_{\bk}^{-1}.
			\]
		\end{comment}
		By Corollary \ref{cor:conv} (see also Proposition \ref{prop:conv0} (2)), it suffices to show that given any $M>0$ and $\Phi'\in \CS(\bk^{n\times n})$, the following two integrals
		\[
		\int_{G_n}\|g\|^M_{\mathrm{HC}}\,\Phi'(g)\xi_{n+1}(g)|g|_{\bk}^{\frac{n-1}{2}}\od\!g
		\]
		and
		\[
		\int_{R_m}\| r'\|_{\rm HC}^M\,\phi(e_m r)(\xi_{n+1}\chi)(r)|r|_\bk^{s'-s+\frac{n+1}{2}} \od\!r
		\]
		are absolutely convergent for $\Re(\xi_{n+1})$ sufficiently large, where $\|g\|_{\mathrm{HC}}:=\|g\|+\|g^{-1}\|$ for $\|\cdot\|$ the standard norm on $\bk^{n\times n}$ (\emph{cf}. \cite[Section 3.1]{J09}) and $\|r'\|_{\rm HC}$ is similar. The absolute convergence of the first integral follows from \cite[Lemma 3.3 (ii)]{J09}, and that of the second integral follows from Tate's thesis directly.
	\end{proof}

	\subsubsection{$\Lambda$-side}
	
	We turn to the consideration of $\Lambda_{n+1}(s,s',f',\phi,\chi)$. Observe that
	\[
	\begin{bmatrix}
		-\gamma_m^{-1} & \\
		& \gamma_m^{-1}
	\end{bmatrix}z_{n+1}\begin{bmatrix}
		-\gamma_m & \\
		& \gamma_m
	\end{bmatrix}=\begin{bmatrix}
		1_{m-1} & & w_{m-1} & -{^tv_{m-1}}\\
		& 1 & & -1\\
		& & 1_{m-1} & \\
		& & & 1
	\end{bmatrix}=:z_{n+1}',
	\]
	with the matrix $\gamma_m$ defined by
	\begin{equation}\label{matrixgamma}
		\gamma_m:=\left[\begin{smallmatrix}
			1 &\\
			-1 & 1 \\
			& -1 & 1 & \\
			& & \ddots & \ddots & \\
			& & & -1 & 1
		\end{smallmatrix}\right]\in\GL_m(\Z).
	\end{equation}
	By changing variables $h_1\mapsto-\gamma_mh_1$, $h_2\mapsto\gamma_mh_2$ and noticing that $v_m\gamma_m=e_m$ we obtain
	\begin{equation}\label{Lambdaeven1}
		\begin{aligned}
			\Lambda_{n+1}(s,s',f',\phi,\chi)=(\xi_1\cdots\xi_m)(-1)\int_{H_{n+1}}f'(z_{n+1}'h\sigma_{n+1}^{-1})\phi(e_mh_2)\chi(h_2)|h_1|_{\bk}^{s-\frac{1}{2}}|h_2|_{\bk}^{s'-s+\frac{1}{2}}\od\!h.
		\end{aligned}
	\end{equation}

	Define a subgroup $V_{n+1}$ of $H_{n+1}$ by
	\[
	V_{n+1}:=\Set{u_y:=\begin{bmatrix}
			1_m & & \\
			& 1_{m-1} & {^ty}\\
			& & 1
		\end{bmatrix} : y\in\bk^{m-1} }.
	\]
	Then the multiplication map
	\[
	V_{n+1}\times H_{n}^+\times R_m\to H_{n+1} 
	\]
	is an embedding with open dense image, where we view $R_m$ as a subgroup of $H_{n+1}$ via 
	\[
	r\mapsto \begin{bmatrix}
		1_m & \\
		& r
	\end{bmatrix},\qquad r\in R_m.
	\]
	The integral along $H_{n+1}$ in $\eqref{Lambdaeven1}$ equals
	\begin{equation}\label{Lambdaeven2}
		\int_{R_m}\int_{H_n}\int_{\bk^{m-1}}f'(z_{n+1}'u_y(h\sigma_n^{-1})^+r')\phi(e_mr)\chi(h_2^+r)|h_1|_{\bk}^{s-\frac{1}{2}}|h_2^+|_{\bk}^{s'-s-\frac{1}{2}}|r|_{\bk}^{s'-s+\frac{1}{2}}\od\!y\od\!h\od\!r.
	\end{equation}

	One checks that
	\[
	\left[\begin{array}{c|c}
		1_n & 0
	\end{array}\right]z_{n+1}'u_y=\left[\begin{array}{ccc|c}
		1_{m-1} & 0 & w_{m-1} & -{^tv_{m-1}}+w_{m-1}{^t}y\\
		0 & 1 & 0 & -1\\
		0 & 0 & 1_{m-1} & {^ty}
	\end{array}\right]=:\left[\begin{array}{c|c}
		z_n & z_n{^tz_y}
	\end{array}\right],
	\]
	where $z_y:={(-v_m,y)}$. For $h\in H_n$, $y\in \bk^{m-1}$, $r\in R_m$, we have by \eqref{gs}
	\[
	\begin{aligned}
		&f'(z_{n+1}'u_y(h\sigma_n^{-1})^+r')\\
		=\ &\xi_{n+1}((h\sigma_n^{-1})^+r')|h^+r'|_{\bk}^{\frac{n}{2}}\int_{G_n}\Phi\left(g\left[\begin{array}{c|c}
			z_nh\sigma_n^{-1} & z_n{^tz_y}
		\end{array}\right]r'\right)f(g^{-1})\xi_{n+1}(g)|g|_{\bk}^{\frac{n+1}{2}}\od\!g\\
		=\ &|h|_{\bk}^{-\frac{1}{2}}\xi_{n+1}(r)|r|_{\bk}^{\frac{n}{2}}\int_{G_n}\Phi\left(g\left[\begin{array}{c|c}
			1_n & \sigma_nh^{-1}\cdot{^tz_y}
		\end{array}\right]r'\right)f(z_nh\sigma_n^{-1}g^{-1})\xi_{n+1}(g)|g|_{\bk}^{\frac{n+1}{2}}\od\!g\\
		=\ &|h|_{\bk}^{-\frac{1}{2}}\xi_{n+1}(r)|r|_{\bk}^{\frac{n}{2}}\int_{G_n}\Phi_{g,r}(z_yh^{\iota})f(z_nh\sigma_n^{-1}g^{-1})\xi_{n+1}(g)|g|_{\bk}^{\frac{n+1}{2}}\od\!g.
	\end{aligned}
	\]
	Here in the second equality we change the variable $g\mapsto g(z_nh\sigma_n^{-1})^{-1}$. Set $\Phi_{g,r}^-(z_1,z_2):=\Phi_{g,r}(-z_1,z_2)$ and note that
	\[
	\int_{\bk^{m-1}}\Phi_{g,r}(z_yh^{\iota})\od\!y=|h_2|_{\bk}\mathcal{F}_{\overline{\psi}}^2(\Phi^-_{g,r})(v_mh_1^{\iota},0).
	\]
	By arguments similar to those in the proof of Lemma \ref{lem:conv} and Fubini's Theorem, we obtain that
	\begin{equation}\label{double}
		\begin{aligned}
			\eqref{Lambdaeven2}=&\int_{R_m}\int_{G_n}\phi(e_mr)(\xi_{n+1}\chi)(r)|r|_{\bk}^{s'-s+\frac{n+1}{2}}\xi_{n+1}(g)|g|_{\bk}^{\frac{n+1}{2}}\\
			&\cdot\int_{H_n}f(z_nh\sigma_n^{-1}g^{-1})\mathcal{F}^2_{\overline{\psi}}(\Phi^-_{g,r})(v_mh_1^{\iota},0)\chi(h_2)|h_1|^{s-1}_{\bk}|h_2|_{\bk}^{s'-s}\od\!h\od\!g\od\!r.
		\end{aligned}
	\end{equation}
	Comparing with \eqref{Lambda2}, we reach the recurrence relation
	\begin{equation}
		\label{rec:evenLambda}
		\begin{aligned}
			&\Lambda_{n+1}(s,s',f',\phi,\chi)=\int_{R_m}\int_{G_n}\phi(e_mr)(\xi_{n+1}\chi)(r)|r|_{\bk}^{s'-s+\frac{n+1}{2}}\xi_{n+1}(g)|g|_{\bk}^{\frac{n+1}{2}}\\
			&\qquad\qquad\cdot\chi(-1)^{m-1}(\xi_{m}\cdots\xi_n)(-1)\cdot\Lambda_n(1-s,1-s',{^tg}.\widetilde{f},\mathcal{F}^2_{\overline{\psi}}(\Phi_{g,r}^-)(\cdot,0),\chi^{-1})\od\!g\od\!r.
		\end{aligned}
	\end{equation}
	
	\begin{comment}
		\begin{leml}\label{lem:conv'}
			Assume $(s,s')\in\Omega_{\xi',\chi}^{n+1}$, then the double integral in \eqref{double} as well as the integral defining $\Lambda_{n+1}(s,s',f',\phi,\chi)$ converges absolutely when $\Re(\xi_{n+1})$ is sufficiently large.
		\end{leml}
		
		\begin{proof}
			Using proposition 3.1
			
			Note that $(s,s')\in\Omega_{\xi,\chi}^n$ and $(1-s,1-s')\in\Omega_{\widetilde{\xi},\chi^{-1}}^n$. Therefore, the integral defining $\Lambda_n(1-s,1-s',{^tg}.\widetilde{f},\mathcal{F}^2_{\overline{\psi}}(\Phi_{g,r}^-)(\cdot,0),\chi^{-1})$ converges absolutely by the induction assumption $(\textrm{MF}_n)$. Then the lemma can be proved by the same arguments as in the proof of Lemma \ref{lem:conv}.
		\end{proof}
	\end{comment}

	\subsubsection{Comparison between $\RZ$-side and $\Lambda$-side}\label{sec:comparison}
	
	We now compare \eqref{rec:even} and \eqref{rec:evenLambda} using $(\mathrm{FE}_{n})$ and $(\mathrm{MF}_n)$. 

    Let $(s,s',\xi)\in\Omega_{\chi}^n$ and $(1-s,1-s',\widetilde{\xi})\in\Omega_{\chi^{-1}}^n$ with $\widetilde{\xi}=(\xi_n^{-1},\cdots,\xi_1^{-1})$ by Remark \ref{rmk:Omega}. By $(\mathrm{FE}_n)$, we have that
	\[
	\begin{aligned}
		&\gamma(s,I(\xi),\psi)\gamma(s',I(\xi),\wedge^2\otimes\chi,\psi)\cdot\RZ_n(s,s',W_{g^{-1}.f},\mathcal{F}_{\overline{\psi}}(\Phi_{g,r})(\cdot,0),\chi)\\
		=\,&(\xi_1\cdots\xi_n)(-1)\cdot\RZ_n(1-s,1-s',W_{{^tg}.\widetilde{f}},\mathcal{F}^2_{\overline{\psi}}(\Phi^-_{g,r})(\cdot,0),\chi^{-1}).
	\end{aligned}
	\]
	Applying $(\mathrm{MF}_n)$ for $\widetilde{\xi}$, we obtain 
	\[
	\begin{aligned}
		&\Lambda_n(1-s,1-s',{^tg}.\widetilde{f},\mathcal{F}^2_{\overline{\psi}}(\Phi^-_{g,r})(\cdot,0),\chi^{-1})\\
		=\ &c(\widetilde{\xi})\cdot\prod_{1\leq i\leq m-1}\gamma(1-s,\xi_{n+1-i}^{-1},\overline{\psi})\cdot\prod_{1\leq i<j\leq n-i}\gamma(1-s',\xi^{-1}_{n+1-i}\xi^{-1}_{n+1-j}\chi^{-1},\overline{\psi})\\
		&\cdot\RZ_n(1-s,1-s',W_{{^tg}.\widetilde{f}},\mathcal{F}^2_{\overline{\psi}}(\Phi^-_{g,r})(\cdot,0),\chi^{-1}).
	\end{aligned}
	\]
	Using 
	\[
	\gamma(s,\omega,\psi)\gamma(1-s,\omega^{-1},\overline{\psi})=1\qquad \text{ for any }\omega\in\widehat{\bk^{\times}},
	\]
	it is straightforward to check that
	\[
	\begin{aligned}
		&\gamma(s,I(\xi),\psi)\gamma(s',I(\xi),\wedge^2\otimes\chi,\psi)\\
		&\cdot\prod_{1\leq i\leq m-1}\gamma(1-s,\xi_{n+1-i}^{-1},\overline{\psi})\cdot\prod_{1\leq i<j\leq n-i}\gamma(1-s',\xi^{-1}_{n+1-i}\xi^{-1}_{n+1-j}\chi^{-1},\overline{\psi})\\
		= \ &\prod_{1\leq i\leq m}\gamma(s,\xi_i,\psi)\cdot\prod_{1\leq i<j\leq n+1-i}\gamma(s',\xi_i\xi_j\chi,\psi).
	\end{aligned}
	\]
	Therefore
	\[
	\begin{aligned}
		&\prod_{1\leq i\leq m}\gamma(s,\xi_i,\psi)\cdot\prod_{1\leq i<j\leq n+1-i}\gamma(s',\xi_i\xi_j\chi,\psi)\cdot\RZ_n(s,s',W_{g^{-1}.f},\mathcal{F}_{\overline{\psi}}(\Phi_{g,r})(\cdot,0),\chi)\\
		=\ &\chi(-1)^{\frac{(m-1)(m-2)}{2}}(\xi_{m}\cdots\xi_n)(-1)\cdot\Lambda_n(1-s,1-s',{^tg}.\widetilde{f},\mathcal{F}^2_{\overline{\psi}}(\Phi^-_{g,r})(\cdot,0),\chi^{-1})
	\end{aligned}
	\]
	which implies \eqref{MFn+1} by combining \eqref{rec:even} and \eqref{rec:evenLambda}.

	\subsection{The case $G_{2m}\to G_{2m+1}$}	
	
	Assume that $n=2m$ and $f'=\mathrm{g}^+_{\Phi,f,\xi'}$ as in \eqref{gs}. Again, the absolute convergence of the multiple integrals in our computation can be shown by arguments similar to those in the proof of Lemma \ref{lem:conv}; we omit the details.
    
	\subsubsection{$\RZ$-side}
	Noting that
	\[
	\sigma_{n+1}=\sigma_n^+\varsigma_n\quad \text{where}\quad \varsigma_n:=\begin{bmatrix}
		1_m &  & \\
		& & 1_m\\
		& 1 & 
	\end{bmatrix},
	\]
	for $h_1,h_2\in G_m$ we have
	\[
	\sigma_{n+1}\begin{bmatrix}
		h_1^+ & \\
		& h_2
	\end{bmatrix}\sigma_{n+1}^{-1}=\left(\sigma_n\begin{bmatrix}
		h_1 & \\
		& h_2
	\end{bmatrix}\sigma_n^{-1}\right)^+.
	\]
	Define a subgroup $R_{m+1}$ of $G_{m+1}$ as in \eqref{Rm}, and write
	\[
	r':=J(r,1_m),\qquad r\in R_{m+1},
	\]
	where $J$ is the map \eqref{Jmap}. Then we need to calculate
	\[
	\begin{aligned}
		\RZ_{n+1}(s,s',W_{f'},\phi,\chi)=\int_{R_{m+1}}\int_{N_n\cap H_n\backslash H_n}W_{f'}((\sigma_nh\sigma_n^{-1})^+r')\phi(e_{m+1}r)|h_1^+|_{\bk}^{s-1}|h_2|_{\bk}^{s'-s}|r|_{\bk}^{s}\chi(h_2)\od\!h\od\!r.
	\end{aligned}
	\] 
	
	For $g\in G_n$ and $r\in R_{m+1}$, introduce a function $\Phi_{g,r}\in\CS(\bk^n)$ by
	\[
	\Phi_{g,r}(z):=\Phi\left(g\left[\begin{array}{c|c}
		1_n & \sigma_n{^tz}
	\end{array}\right]r'\right),\qquad z\in\bk^n.
	\]
	The same computation as in Section \ref{sec:oddZ} shows the recurrence relation
	\begin{equation}\label{rec:odd}
		\begin{aligned}
			\RZ_{n+1}(s,s',W_{f'},\phi,\chi)=&\int_{R_{m+1}}\int_{G_n}\phi(e_{m+1}r)\xi_{n+1}(r)|r|_{\bk}^{s+\frac{n}{2}}\xi_{n+1}(g)|g|_{\bk}^{\frac{n+1}{2}}\\
			&\qquad\cdot\RZ_n(s,s',W_{g^{-1}.f},\mathcal{F}_{\overline{\psi}}(\Phi_{g,r})(0,\cdot),\chi)\od\!g\od\!r.
		\end{aligned}
	\end{equation}

	\subsubsection{$\Lambda$-side}

	Let $\gamma_m$ be the matrix given in \eqref{matrixgamma} and $E_m={}^t v_m v_{m+1}$ the $m\times(m+1)$ matrix with all entries $1$. Observe that 
	\[
	\begin{aligned}
		&\begin{bmatrix}
			\gamma_{m+1}^{-1} & \\
			E_{m} & -\gamma_m^{-1}
		\end{bmatrix}z_{n+1}\begin{bmatrix}
			\gamma_{m+1} & \\
			& {^t\gamma}_m
		\end{bmatrix}=\begin{bmatrix}
			1_{m} & 0 & w_{m}\\
			0 & {^tv_{m}} & 1_{m}\\
			0 & 1& 0 
		\end{bmatrix}=:z_{n+1}'.
	\end{aligned}
	\]
	Changing variables $h_1\mapsto\gamma_{m+1}h_1$, $h_2\mapsto {^t\gamma_m}h_2$ and noticing that $v_{m+1}\gamma_{m+1}=e_{m+1}$, we need to calculate
	\begin{equation}
		\label{Lambdaodd1}
		\begin{aligned}
			&\Lambda_{n+1}(s,s',f',\phi,\chi)\\
			=\ &\int_{H_{n+1}}f'(z_{n+1}h\sigma_{n+1}^{-1})\phi(v_{m+1}h_1)\chi(h_2)|h_1|_{\bk}^s|h_2|_{\bk}^{s'-s}\od\!h\\
			=\ &(\xi_{m+2}\cdots\xi_{n+1})(-1)\cdot\int_{H_{n+1}}f'(z_{n+1}'h\sigma_{n+1}^{-1})\phi(e_{m+1}h_1)\chi(h_2)|h_1|_{\bk}^{s}|h_2|_{\bk}^{s'-s}\od\!h.
		\end{aligned}
	\end{equation}
	
	Define a subgroup $V_{n+1}$ of $H_{n+1}$ by
	\[
	V_{n+1}:=\Set{u_y:=\begin{bmatrix}
			1_m & {^ty} & \\
			& 1 & \\
			& & 1_m
		\end{bmatrix} : y\in\bk^m}.
	\]
	Then the multiplication map
	\[
	V_{n+1}\times \varsigma_n^{-1}H_{n}^+\varsigma_n\times R_{m+1}\to H_{n+1}
	\]
	is an embedding with open dense image, where we view $R_{m+1}$ as a subgroup of $H_{n+1}$ via
	\[
	r\mapsto\begin{bmatrix}
		r & \\
		& 1_m
	\end{bmatrix},\qquad r\in R_{m+1}.
	\] 
	Then the integral over $H_{n+1}$ in \eqref{Lambdaodd1} can be written as
	\[
	\begin{aligned}
		\int_{R_{m+1}}\int_{H_n}\int_{\bk^m}f'(z_{n+1}'u_y\varsigma_n^{-1}(h\sigma_n^{-1})^+r')\phi(e_{m+1}r)|h_1^+|_{\bk}^{s-1}|h_2|^{s'-s}_{\bk}|r|_{\bk}^s\chi(h_2)\od\!y\od\!h\od\!r.
	\end{aligned}
	\]
	
	Note that
	\[
	\left[\begin{array}{c|c}
		1_n & 0
	\end{array}\right]z_{n+1}'u_y\varsigma_n^{-1}=\left[\begin{array}{cc|c}
		1_m & w_m & {^ty}\\
		& 1_m & {^tv_m}
	\end{array}\right]=\left[\begin{array}{c|c}
		z_n & {^tz_y}
	\end{array}\right],
	\]
	where $z_y:=(y,v_m)$. For $h\in H_{n}$, $y\in\bk^m$ and $r\in R_{m+1}$, by \eqref{gs} we have 
	\[
	\begin{aligned}
		&f'(z_{n+1}'u_y\varsigma_n^{-1}(h\sigma_n^{-1})^+r')\\
		=\ &\xi_{n+1}((h\sigma_n^{-1})^+r')|h^+r'|_{\bk}^{\frac{n}{2}}\int_{G_n}\Phi\left(g\left[\begin{array}{c|c}
			z_nh\sigma_n^{-1} & ^tz_y
		\end{array}\right]r'\right)f(g^{-1})\xi_{n+1}(g)|g|_{\bk}^{\frac{n+1}{2}}\od\!g\\
		=\ &|h|_{\bk}^{-\frac{1}{2}}\xi_{n+1}(r)|r|_{\bk}^{\frac{n}{2}}\int_{G_n}\Phi_{g,r}(z_y'h^{\iota})f(z_nh\sigma_n^{-1}g^{-1})\xi_{n+1}(g)|g|_{\bk}^{\frac{n+1}{2}}\od\!g.
	\end{aligned}
	\]
	Here  $z_y':=(y-v_m,v_m)$, and in the second equality we change the variable $g\mapsto g(z_nh\sigma_n^{-1})^{-1}$. Note that
	\[
	\int_{\bk^m}\Phi_{g,r}(z_y'h^{\iota})\od\!y=|h_1|_{\bk}\mathcal{F}^1_{\overline{\psi}}(\Phi_{g,r})(0,v_mh_2^{\iota}).
	\]
	Then by the same arguments as in Lemma \ref{lem:conv} and Fubini's Theorem, we obtain
	\[
	\begin{aligned}
		\eqref{Lambdaodd1}=\,&(\xi_{m+2}\cdots\xi_{n+1})(-1)\int_{R_{m+1}}\int_{G_n}\phi(e_{m+1}r)\xi_{n+1}(r)|r|_{\bk}^{s+\frac{n}{2}}\xi_{n+1}(g)|g|_{\bk}^{\frac{n+1}{2}}	\\
		&\cdot\int_{H_n}f(z_nh\sigma_n^{-1}g^{-1})\mathcal{F}^1_{\overline{\psi}}(\Phi_{g,r})(0,v_mh_2^{\iota})|h_1|^{s-\frac{1}{2}}_{\bk}|h_2|_{\bk}^{s'-s-\frac{1}{2}}\chi(h_2)\od\!h\od\!g\od\!r,
	\end{aligned}
	\]
	and by \eqref{Lambda1} we reach the recurrence relation 
	\begin{equation}\label{rec:oddLambda}
		\begin{aligned}
			&\Lambda_{n+1}(s,s',f',\phi,\chi)=\int_{R_{m+1}}\int_{G_n}\phi(e_{m+1}r)\xi_{n+1}(r)|r|_{\bk}^{s+\frac{n}{2}}\xi_{n+1}(g)|g|_{\bk}^{\frac{n+1}{2}}\\
			&\qquad\qquad\cdot(\xi_{m+2}\cdots\xi_{n+1})(-1)\cdot\Lambda_n(1-s,1-s',{^tg}.\widetilde{f},\mathcal{F}^1_{\overline{\psi}}(\Phi_{g,r})(0,\cdot),\chi^{-1})\od\!g\od\!r.
		\end{aligned}
	\end{equation}

	\subsubsection{Comparison between $\RZ$-side and $\Lambda$-side}
	
	As in Section \ref{sec:comparison}, by $(\mathrm{FE}_n)$ and $(\mathrm{MF}_n)$ we have
	\[
	\begin{aligned}
		&\prod_{1\leq i\leq m}\gamma(s,\xi_i,\psi)\cdot\prod_{1\leq i<j\leq n+1-i}\gamma(s',\xi_i\xi_j\chi,\psi)\cdot\RZ_n(s,s',W_{g^{-1}.f},\mathcal{F}_{\overline{\psi}}(\Phi_{g,r})(0,\cdot),\chi)\\
		=\ &\chi(-1)^{\frac{(m-1)m}{2}}\cdot\Lambda_n(1-s,1-s',{^tg}.\widetilde{f},\mathcal{F}^1_{\overline{\psi}}(\Phi_{g,r})(0,\cdot),\chi^{-1}),
	\end{aligned}
	\]
	which implies \eqref{MFn+1} by combining \eqref{rec:odd} and \eqref{rec:oddLambda}.

	\subsection{Completion of the induction}\label{sec:conv}

Retain the previous notations, especially
\[
	\xi = (\xi_1,\xi_2,\dots, \xi_n) \in (\widehat{\bk^\times})^n,\quad \xi' = (\xi_1, \xi_2, \dots, \xi_n, \xi_{n+1})\in (\widehat{\bk^\times})^{n+1}. 
	\]
We will use the following elementary lemma (see \cite[Theorem II.5b]{Wi41}). 

\begin{leml}\label{lemma5.3}
    Let $\mu$ be a positive measure on a measurable space $X$, and let $a:X\to\R$ be a measurable function.  Define the integral 
    \[
    F(z):=\int_X e^{za(x)}\mathrm{d}\mu(x),\qquad z\in\C.
    \]
    Let $J_0\subset J$ be two nonempty open intervals in $\R$. Suppose that $F(t)<\infty$ for every $t\in J_0$ and there exists a holomorphic function $G:U\to\C$ on an open set $U\subset\C$ containing $J$ such that $G(t)=F(t)$ for every $t\in J_0$. Then the integral $F(z)$ converges absolutely for every $z\in\C$ with $\Re (z)\in J$, defines a holomorphic function on the open strip
    \[
    \{z\in\C:\Re (z)\in J\}
    \]
    and satisfies $F(t)=G(t)$ for every $t\in J$.
\end{leml}

   \begin{prpl}\label{proposition5.4}
       Assume that $(\mathrm{MF}_n)$ and $(\mathrm{FE}_n)$ hold. For all $(s,s',\xi')\in\Omega_{\chi}^{n+1}$, $f'\in I(\xi')$, and $\phi\in\CS(\bk^{\lfloor\frac{n}{2}+1\rfloor})$, we have that
       \[
		\begin{aligned}
			\Lambda_{n+1}(s, s', f',\phi,\chi)=c(\xi')\cdot\prod_{i=1}^{\lceil\frac{n}{2}\rceil}\gamma(s,\xi_i,\psi)\cdot\prod_{1\leq i<j\leq n+1-i}\gamma(s',\xi_i\xi_j\chi,\psi)\cdot 
			\oZ_{n+1}(s, s', W_{f'}, \phi, \chi),
		\end{aligned}
		\]
		where the respective integrals defining $\Lambda_{n+1}(s, s', f',\phi,\chi)$ and $\oZ_{n+1}(s, s', W_{f'}, \phi, \chi)$ converge absolutely.
   \end{prpl}

    \begin{proof}
    The absolute convergence of the integral defining $\oZ_{n+1}(s, s', W_{f'}, \phi, \chi)$ follows from Corollary \ref{cor:conv}. Let
    \[
    \xi'_u:=(\xi_1,\xi_2,\dots,\xi_n,\xi_{n+1}|\cdot|_{\bk}^u)\in(\widehat{\bk^{\times}})^{n+1}
    \]
    and $f'_u\in I(\xi'_u)$ be the standard section with $f_0'=f'$. Denote
    \[
    \Upsilon(u):=c(\xi_u')\cdot\prod_{i=1}^{\lceil\frac{n}{2}\rceil}\gamma(s,\xi_i,\psi)\cdot\prod_{1\leq i<j\leq n+1-i}\gamma(s',\xi_i\xi_j\chi,\psi)\cdot 
			\oZ_{n+1}(s, s', W_{f_u'}, \phi, \chi).
    \]
    Then in the previous two subsections, we have shown that
    \[
    \Lambda_{n+1}(s,s',f_u',\phi,\chi)=\Upsilon(u),
    \]
    whenever $\Re(u)$ is sufficiently large and both sides are absolutely convergent. By taking an unramified twist and absolute values, we may assume that $\xi_i=|\cdot|_{\bk}^{\Re(\xi_i)}$, $\chi=\mathbf{1}$ is trivial, and $f',\phi$ are non-negative real valued. One shows that the integral defining $\Lambda_{n+1}(s,s',f_u',\phi,\chi)$, as a function of $u$, is of the form
    \[
    \int_{H_{n+1}}e^{ua(h)}\mathrm{d}\mu(h)
    \]
    for some positive measure $\mu$ on $H_{n+1}$ and measurable function $a:H_{n+1}\to\R$. Using Lemma \ref{lemma5.3}, we obtain that the integral defining $\Lambda_{n+1}(s,s',f_u',\phi,\chi)$ is absolutely convergent at $u=0$ and 
    \[
    \Lambda_{n+1}(s,s',f_0',\phi,\chi)=\Upsilon(0),
    \]
    which completes the proof of the proposition.
    \end{proof}

    By Proposition \ref{proposition5.4} and Remark \ref{rmk:Omega}(1), the integral defining $\Lambda_{n+1}(1-s, 1-s', \widetilde{f'},\widehat{\phi},\chi^{-1})$ converges absolutely for $(s,s',\xi')\in\Omega_{\chi}^{n+1}$, $f'\in I(\xi')$, and $\phi\in\CS(\bk^{\lfloor\frac{n}{2}+1\rfloor})$. Recall that we have proved $(\mathrm{FE}_{n+1}')$ on $\Omega_{\chi}^{n+1}$ in Section \ref{sec:FE'}, and hence
    \[
    (\mathrm{MF}_{n+1})+(\mathrm{FE}_{n+1}')\Longrightarrow(\mathrm{FE}_{n+1}).
    \]
    Together with Proposition \ref{proposition5.4}, we complete the induction step
    \[
     (\mathrm{MF}_{n})+(\mathrm{FE}_{n})\Longrightarrow(\mathrm{MF}_{n+1})+(\mathrm{FE}_{n+1}).
    \]

Recall the domain $\widehat\Omega^n_\chi$ in \eqref{hatomega}. We now prove the following proposition on the absolute convergence and meromorphic continuation of the open orbit integral.
    
\begin{prpl}\label{openintegralconv}
		For all $(s, s', \xi)\in \widehat\Omega^n_\chi$, $f\in I(\xi)$ and $\phi\in\CS(\bk^m)$, the integral
		\[
		\Lambda(s, s', f, \phi, \chi) :=  \int_{H_n} f(z_n h \sigma_n^{-1}) \phi(v_m.h)  \chi(h_2) \eta_{n, s, s'}(h) \od\! h
		\]
		converges absolutely. Moreover, for a standard section $\xi\mapsto f_\xi$ on a connected component $\CM$ of $(\widehat{\bk^\times})^n$, the function 
		$
		(s, s', \xi) \mapsto \Lambda(s, s', f_\xi,\phi,\chi)
		$
		defined on $\widehat\Omega_\chi^n \cap (\BC^2\times \CM)$ has a meromorphic continuation to $\widetilde\Omega_\chi^n\cap(\BC^2\times \CM)$,  where
		\[
		\widetilde\Omega_\chi^n:= \Set{ (s, s',\xi ) \in \BC^2\times (\widehat{\bk^\times})^n  :  \begin{array}{l} \Re(\xi_1)<\Re(\xi_2)<\cdots < \Re(\xi_{n}), \\
				-  \Re(\xi_{m'+1}) < \Re(s)  < 1 - \Re(\xi_{m'})	
		\end{array} }.
		\]
	\end{prpl}

    \begin{proof}
    By $(\mathrm{FE}_n)$ and Lemma \ref{lem:red}, $\RZ^{\circ}(s,s',W_{f_{\xi}},\phi,\chi)$ is holomorphic on $\C^2\times\mathcal{M}$. By $(\mathrm{MF}_n)$, for $(s,s',\xi)\in\Omega_{\chi}^n$, we have
    \begin{equation}\label{identity}
    \begin{aligned}
        \Lambda(s,s',f_{\xi},\phi,\chi)=\,&c(\xi)\cdot\prod_{i=1}^{m'}\varepsilon(s,\xi_i,\psi)\RL(1-s,\xi_i^{-1})\cdot\prod_{i=m'+1}^n\RL(s,\xi_i)\cdot\prod_{\substack{1\leq i<j\leq n\\ i+j>n}}\RL(s',\xi_i\xi_j\chi)\\
        \cdot&\prod_{1\leq i<j\leq n-i}\varepsilon(s',\xi_i\xi_j\chi,\psi)\RL(1-s',\xi_i^{-1}\xi_j^{-1}\chi^{-1})\cdot\RZ^{\circ}(s,s',W_{f_{\xi}},\phi,\chi),
    \end{aligned}
    \end{equation}
    where the right-hand side is meromorphic on $\C^2\times\CM$. By taking an unramified twist and absolute values, we may assume that $\xi_i=|\cdot|_{\bk}^{\Re(\xi_i)}$, $\chi=\mathbf{1}$ is trivial, and $f,\phi$ are non-negative real valued. Take
    \[
    \emptyset\neq J_0:=(-\Re(\xi_1),1-\Re(\xi_n))\subset J:=(-\Re(\xi_{m'+1}),1-\Re(\xi_{m'})).
    \]
    The same argument as in Proposition \ref{proposition5.4} using Lemma \ref{lemma5.3} shows that the integral defining $\Lambda(s,s',f,\phi,\chi)$ is absolutely convergent. The required meromorphic continuation follows from the identity \eqref{identity}.
    \end{proof}

    By Example \ref{example}, the preceding induction proves Theorem \ref{thm:MF_n} and Theorem \ref{thm2:FE_n}. By the reduction in Section \ref{sec:red}, especially Lemma \ref{lem:red}, we obtain Theorem \ref{thm:FE_n}. By \eqref{identity}, the open orbit integral admits a meromorphic continuation to $\C^2\times\CM$, proving Theorem \ref{thm:FE'_n}(2). Consequently, the identity \eqref{eq:FE'}, already established on $\Omega_{\chi}^n$, extends meromorphically to $\C^2\times\CM$. Since
    \[
    (s,s',\xi)\in\widehat{\Omega}_{\chi}^n \Longleftrightarrow(1-s,1-s',\widetilde{\xi})\in\widehat{\Omega}^n_{\chi^{-1}},
    \]
    the integrals defining both
    \[
\Lambda(s,s',f,\phi,\chi)\qquad\text{and}\qquad\Lambda(1-s,1-s',\widetilde{f},\widehat{\phi},\chi^{-1})
    \]
    converge absolutely on $\widehat{\Omega}_{\chi}^n$. Thus \eqref{eq:FE'} holds on $\widehat{\Omega}_{\chi}^n$ as an identity of absolutely convergent integrals, proving Theorem \ref{thm:FE'_n}(1).

	\section*{Acknowledgments}
	 Y. Jin was supported by National Natural Science Foundation of China No. 12601062. D. Liu was supported in part by National Key R \& D Program of China No. 2022YFA1005300 and National Natural Science Foundation of China No. 12526208.  B. Sun was supported in part by National Key R \& D Program of China No. 2022YFA1005300  and New Cornerstone Science Foundation.

    After the paper was written, ChatGPT-6 Astra was used to proofread the manuscript and verify computations, helping to identify and correct various errors in earlier versions.

\end{document}